\documentclass[11pt,a4paper]{article}

\usepackage[utf8]{inputenc}
\usepackage[T1]{fontenc}
\usepackage[english]{babel}
\usepackage{microtype}
\usepackage{enumitem}
\usepackage{multicol}
\usepackage[utf8]{inputenc}
\usepackage[T1]{fontenc}
\usepackage[english]{babel}
\setlist{itemsep=\smallskipamount,topsep=\medskipamount,parsep=0pt,partopsep=0pt}

\DeclareSymbolFont{extrasymbols}{U}{wasy}{m}{n}
\SetSymbolFont{extrasymbols}{bold}{U}{wasy}{b}{n}

\DeclareMathSymbol{\pentagon}{\mathord}{extrasymbols}{68}

\usepackage[a4paper,margin=3cm]{geometry}
\usepackage{graphicx}
\usepackage[dvipsnames]{xcolor}
\usepackage{tikz}
\usetikzlibrary{calc,backgrounds}
\definecolor{mypurple}{RGB}{120,80,210}
\definecolor{myorange}{RGB}{235,145,35}
\definecolor{mypink}{RGB}{225,95,170}
\usepackage{amsmath,amsthm,amssymb}
\usepackage{mathtools}
\usepackage[hyphens]{url}
\usepackage[colorlinks=true,allcolors=MidnightBlue]{hyperref}
\usepackage[nameinlink,noabbrev]{cleveref}

\newenvironment{subproof}[1][\proofname]
  {\begin{proof}[#1]}
  {\end{proof}}

\newtheorem{theorem}{Theorem}[section]
\newtheorem{proposition}[theorem]{Proposition}
\newtheorem{lemma}[theorem]{Lemma}
\newtheorem{fact}[theorem]{Fact}
\newtheorem{corollary}[theorem]{Corollary}

\newtheorem{claim}[theorem]{Claim}
\newtheorem{conjecture}[theorem]{Conjecture}

\theoremstyle{remark}

\newtheorem{remark}[theorem]{Remark}

\theoremstyle{definition}
\newtheorem{definition}[theorem]{Definition}

\theoremstyle{definition}
\newtheorem{question}{Question}

\crefname{equation}{Equation}{Equations}
\Crefname{equation}{Equation}{Equations}
\crefname{figure}{Figure}{Figures}
\Crefname{figure}{Figure}{Figures}
\crefname{table}{Table}{Tables}
\Crefname{table}{Table}{Tables}
\crefname{section}{Section}{Sections}
\Crefname{section}{Section}{Sections}
\crefname{theorem}{Theorem}{Theorems}
\Crefname{theorem}{Theorem}{Theorems}
\crefname{proposition}{Proposition}{Propositions}
\Crefname{proposition}{Proposition}{Propositions}
\crefname{lemma}{Lemma}{Lemmas}
\Crefname{lemma}{Lemma}{Lemmas}
\crefname{fact}{Fact}{Facts}
\Crefname{fact}{Fact}{Facts}
\crefname{enumi}{Item}{Items}
\Crefname{enumi}{Item}{Items}
\crefname{corollary}{Corollary}{Corollaries}
\Crefname{corollary}{Corollary}{Corollaries}
\crefname{definition}{Definition}{Definitions}
\Crefname{definition}{Definition}{Definitions}
\crefname{exercise}{Exercise}{Exercises}
\Crefname{exercise}{Exercise}{Exercises}
\crefname{claim}{Claim}{Claims}
\Crefname{claim}{Claim}{Claims}
\crefname{conjecture}{Conjecture}{Conjectures}
\Crefname{conjecture}{Conjecture}{Conjectures}
\crefname{problem}{Problem}{Problems}
\Crefname{problem}{Problem}{Problems}
\crefname{example}{Example}{Examples}
\Crefname{example}{Example}{Examples}
\crefname{remark}{Remark}{Remarks}
\Crefname{remark}{Remark}{Remarks}

\newcommand{\eqdef}{\coloneqq}
\newcommand{\mathand}{%
  \mathchoice{\quad\text{and}\quad}{\text{ and }}{\text{ and }}{\text{ and }}%
}

\newcommand{\Z}{\mathbb{Z}}

\newcommand{\Aut}{\operatorname{Aut}}

\newcommand{\diam}{\operatorname{diam}}

\DeclareMathOperator{\dist}{dist}
\DeclareMathOperator{\ex}{ex}
\newcommand{\compl}[1]{{\overline{#1}}}
\newcommand{\blowup}[2]{{#1 \circ \compl{K_{#2}}}}
\newcommand{\twistprod}[3]{{#1 \rtimes_{#2} #3}}
\newcommand{\coarrow}{\mathrel{\rightsquigarrow}}
\newcommand{\arrows}{\rightarrow}
\newcommand{\notarrows}{\nrightarrow}
\newcommand{\Eloop}[1]{E^{\circ}(#1)}
\newcommand{\Earcs}[1]{E^{\circlearrowleft}(#1)}
\newcommand{\Nloop}[2]{N^{\circ}_{#1}(#2)}

\title{Maximum degree of Ramsey co-critical graphs}
\author{
  Yamaan Attwa\thanks{
  Fachbereich Mathematik und Informatik, Freie Universität Berlin. Supported by the Deutsche Forschungsgemeinschaft (DFG, German Research Foundation) under Germany's Excellence Strategy – The Berlin
Mathematics Research Center MATH+ (EXC-2046/1, project ID: 390685689).
  }
  \and
  Anurag Bishnoi\thanks{Delft Institute of Applied Mathematics, TU Delft, The Netherlands.
  Email: \texttt{a.bishnoi@tudelft.nl}\\
  Research supported by the Dutch Research Council (NWO) through the Vidi project ``Extremal problems in finite geometry'' VI.Vidi.243.039.}
  \and
  David Fabian \thanks{Email: \texttt{dfabian@mailbox.org}}
  \and
  Christoph Spiegel\thanks{
  Zuse Institute Berlin, Department AIS2T, Germany. Email: {\tt spiege@zib.de}
  }
}

\begin{document}
\maketitle

\begin{abstract}
    A non-complete graph $G$ is Ramsey co-critical to a target (finite) tuple of graphs $\mathcal{F}$ if there exists a Ramsey coloring of $G$ with respect to $\mathcal{F}$, but adding any edge to $G$ makes such a coloring impossible. When $\mathcal{F}$ is a tuple of cliques, we construct $n$\textit{-vertex} graphs Ramsey co-critical to $\mathcal{F}$ with maximum degree at most $O(n^{1/2})$, which is optimal up to a constant factor depending only on the size of $\mathcal{F}$. This improves the bound $O(n^{3/4})$ due to Szabó in the special case of $\mathcal{F}=(K_3,K_3)$ and gives the first sublinear upper bound in the general case. We also construct $n$\textit{-vertex} graphs of optimal maximum degree $O(n^{1/3})$ which are Ramsey co-critical to $(C_4,C_4)$. Lastly, we prove that every couple $(F,F)$ of connected graphs admits Ramsey co-critical graphs with sublinear maximum degrees. One of the main novelties of our constructions is a twisted graph product which is likely to be of independent interest.  
\end{abstract}

%AI Disclosure Statement
\noindent\textbf{AI Disclosure Statement.} No generative AI was used for writing this paper or for finding any mathematical arguments. 
We do acknowledge the use of ChatGPT to create the explanatory figures and to conduct a standard literature review.

\section{Introduction}
Given a graph $G$ and an $r$\textit{-tuple} of graphs $\mathcal{F}=(F_1,\dots,F_r)$, we say that an edge coloring $c: E(G) \rightarrow [r]$ is \textit{Ramsey with respect to} $\mathcal{F}$ if for every $i \in [r]$, the $i^{th}$ color class is $F_i$\textit{-free}. We say that $G$ \textit{arrows} $\mathcal{F}$, and denote it by $G \rightarrow \mathcal{F}$, if no Ramsey coloring of $G$ with respect to $\mathcal{F}$ exists and write $G \not\rightarrow \mathcal{F} $ when such a coloring exists. The arrow relation is increasing in $G$ under graph containment and so it is meaningful to talk about \textit{minimal Ramsey graphs} of a tuple $\mathcal{F}$, that is, graphs $G$ such that $G \rightarrow \mathcal{F}$ but $G' \not \rightarrow \mathcal{F}$ for every proper subgraph $G' \subsetneq G$.
\medskip

Minimal Ramsey graphs have been the subject of extensive study, especially when the target tuple $\mathcal{F}$ consists of multiple cliques. Of particular significance to our understanding of minimal Ramsey graphs are the extremal graph parameters these graphs take. For instance, the smallest possible number of vertices in a graph that arrows $\mathcal{F}$ is called the \textit{Ramsey number} of $\mathcal{F}$, denoted by $R(\mathcal{F})$, and is the central topic of Ramsey theory (see \cite{bradavc2026off, campos2026exponential, hefty2025improving, ma2026exponential, mattheus2024asymptotics} for some recent progress on these numbers.) The minimum number of edges in a graph that arrows $\mathcal{F}$, i.e. the \textit{size Ramsey number} of $\mathcal{F}$, has also been extensively studied (see \cite{beck1983size, draganic2025size, erdHos1978size}). Ne\v{s}et\v{r}il and Rödl \cite{NesetrilRodl1976}, building on the work of Folkman \cite{Folkman1970}, determined that for every graph $F$ there exists a graph $G_F \rightarrow (F,F)$ such that $\omega(G_F)=\omega(F)$, which is clearly smallest possible. Burr, Erd\H{o}s and Lovász expanded this direction of research and initiated the study of the smallest chromatic number, smallest maximum degree, and smallest minimum degree of minimal Ramsey graphs \cite{Burr-Erdos-Lovasz1976}.
More recently, Reiher and Rödl \cite{reiher2023girth} proved that for every graph $F$ containing a cycle, there exists a graph $G_F$ of the same girth as $F$ such that $G_F \rightarrow (F,F)$. It is noteworthy that the investigation of extremal graph parameters of minimal Ramsey graphs produced a plethora of mathematical methods and connections (see for example \cite{attwa2025improved, bamberg2022minimum} for relations to finite geometry).

\medskip

The notion \textit{dual} to minimal Ramsey graphs certainly did not receive as much attention. We say that a non-complete graph $G$ is \textit{Ramsey co-critical} to a tuple of graphs $\mathcal{F}=(F_1,\dots,F_r)$, or simply $G$ is $\mathcal{F}$\textit{-Ramsey co-critical}, and denote it by $G \coarrow \mathcal{F}$, if $G \not \rightarrow \mathcal{F}$ but $G+\bar{e} \rightarrow \mathcal{F}$ for every non-edge $\bar{e} \in E(\bar{G})$. Here $G+\bar{e}$ simply refers to the graph with vertex set $V(G)$ and edge set $E(G) \cup \{\bar{e}\}$. Trivially, if $G \coarrow \mathcal{F}$, then $v(G)\geq R(\mathcal{F})$. In other words, $\mathcal{F}$\textit{-Ramsey} co-critical graphs are maximal graphs on their own vertex sets that do not arrow $\mathcal{F}$. A well-known conjecture of Hanson and Toft \cite{1987:HansonToft:SaturatedGraphs} speculates on the minimum number of edges of an $n$\textit{-vertex} graph that is Ramsey co-critical to $(K_{t_1},\dots,K_{t_r})$.

\begin{conjecture}[Hanson-Toft \cite{1987:HansonToft:SaturatedGraphs}]\label{conj: HansonToft} 
Let $G$ be an $n$\textit{-vertex} graph co-critical to $\mathcal{K}:=(K_{t_1},\dots,K_{t_r})$, then 
\begin{equation}
e(G) \geq (n-R(\mathcal{K})+2)(R(\mathcal{K})-2) + \binom{R(\mathcal{K})-2}{2}.
\end{equation}
\end{conjecture}

The interested reader can read \cite{2011:ChenEtAl:SaturationGraphs, 2026:Song:CriticalGraphs} for recent developments on the Hanson-Toft conjecture. Note that if the conjecture is true then it must be tight. Indeed, one can construct a tight $n$\textit{-vertex} $\mathcal{K}$\textit{-Ramsey} co-critical graph by \textit{blowing up} one vertex of the complete graph of order $R(\mathcal{K})-1$ with an independent set of order $n-R(\mathcal{K})+2$. Here blowing up a vertex of a graph simply means replacing it with an independent set, and subsequently replacing the edges incident to it with a complete bipartite graph. In fact, this example can be slightly generalized as any \textit{blow up} of $K_{R(\mathcal{K})-1}$ produces a $\mathcal{K}$\textit{-Ramsey} co-critical graph. While such graphs might have the smallest possible number of edges according to Conjecture \ref{conj: HansonToft}, they certainly contain vertices of degree linear in $n$. This begs the question: How small can the maximum degree of a Ramsey co-critical graph be?

\begin{definition}
    Given a tuple of graphs $\mathcal{F}=(F_1,\dots,F_r)$ and a natural number $n \geq R(\mathcal{F})+1$, we define 
    \begin{equation}
        \Delta^*_\mathcal{F}(n):= \min \Bigl\{\Delta(G) \mid v(G)=n, G \coarrow \mathcal{F}\Bigr\},
    \end{equation}
    where $\Delta(G)$ is the maximum degree and $v(G)$ is the order of $G$.
\end{definition}

When $\mathcal{F}= \mathcal{K}=(K_{t_1},\dots, K_{t_r})$, the balanced blowup gives $\Delta^*_\mathcal{F}(n) \leq n-\left\lfloor\frac{n}{R(\mathcal{F})-1}\right\rfloor$. To the best of our knowledge, the only tuple $\mathcal{T}$ which is known to admit a sublinear $\Delta^*_{\mathcal{T}}$ is $\mathcal{T}=(K_3,K_3)$. In 1990 Galluccio, Simonovits, and Simonyi \cite{1995:GallucchioEtAl:CriticalGraphs} proved that $\Delta^*_{\mathcal{T}}(n)\leq O(n^{3/4} \log n)$ utilizing in their construction the lower bound on $R(3,k)$. Six years later, Szabó \cite{1996:Szabo:CriticalGraphs} improved the upper bound to $\Delta^*_\mathcal{T}(n) \leq O(n^{3/4}).$
Szabó's construction incorporates certain finite-geometric $K_3$\textit{-saturated} graphs of low maximum degree discovered by Füredi and Seress \cite{1994:FurediSeress:MaximalGraphs} in an OR-product structure.
Both of the above constructions are tailored specifically for the Ramsey co-criticality of $\mathcal{T}$ and thus do not extend to other clique tuples. 
\medskip

The known lower bound on $\Delta^*_\mathcal{T}$ is easy to prove and generalize. Suppose $\mathcal{F}=(F_1,\dots,F_r)$ is a tuple of $2$\textit{-edge-connected} graphs, and define  
\[\rho(\mathcal{F}) := \underset{i \in [r]}{\max} \underset{uv \in E(F_i)}{\max} \dist_{F_i-uv}(u,v).\]
If $G$ is $\mathcal{F}$\textit{-Ramsey} co-critical then every two distinct vertices of $G$ must be at most distance $\rho(\mathcal{F})$ apart. Indeed, adding any non-edge $\bar{e} \in E(\bar{G})$ to $G$ strictly increases the total number of copies of graphs $F \in \mathcal{F}$ inside $G$, and thus the two endpoints of the non-edge $\bar{e}$ are at most $\rho(\mathcal{F})$ apart in $G$. Therefore, $n=v(G) \leq 1+\Delta(G)+\dots+\Delta(G)^{\rho(\mathcal{F})}$, which implies
\begin{equation}\label{eq: rholowerbound}
    \Delta_\mathcal{F}^*(n)\geq \Omega(n^{1/\rho(\mathcal{F})}).
\end{equation}

In general for a $2$\textit{-edge-connected} graph $F$ on $v(F)$ vertices, Inequality (\ref{eq: rholowerbound}) generously implies $\Delta^*_{(F,\dots,F)}(n) \geq \Omega(n^{\frac{1}{v(F)-1}})$. We will soon discover that for some tuples of graphs, the lower bound in (\ref{eq: rholowerbound}) is actually tight.

\subsection{Our Results}
The first contribution of this paper is closing the existing polynomial gap between the upper and lower bounds in $\Delta^*_\mathcal{T}$. It turns out that the lower bound is tight up to a competitive constant factor. 
\begin{theorem}\label{thm: triangles} 
    Let $\mathcal{T}= (K_3,K_3)$, then  
    \begin{equation*}
       2\sqrt{n-1}-1 \leq \Delta^*_\mathcal{T}(n) \leq \frac{24}{\sqrt{15}}\sqrt{n}+O(n^{1/4}).
    \end{equation*}
   
\end{theorem}
With more work and less fixation on the constant factors, we can in fact prove a much more general theorem when the target tuple consists of cliques. In the next theorem, please note that the lower bound is already provided by Inequality (\ref{eq: rholowerbound}).
\begin{theorem}\label{thm: GeneralCliques}
    Let $\mathcal{K}=(K_{t_1},\dots,K_{t_r})$ where $t_i \geq 3$ for every $i \in [r]$, then
    \begin{equation*}
        \Delta^*_{\mathcal{K}}(n) = \Theta_{t_1,\dots,t_r}(\sqrt{n}).
    \end{equation*}
    
\end{theorem}

 The upper bound constructions of Theorems \ref{thm: triangles} and \ref{thm: GeneralCliques} rely on the following two novel building blocks.
 First, a new asymmetric graph product and second, a family of graphs with highly symmetric Ramsey colorings. 
 The underlying feature common to tuples of cliques of various sizes and which deems our general construction here possible is exactly the following basic fact. If a graph $G$ does not arrow a tuple of cliques, then neither does any blow-up of $G$. This statement is not true in general and its fallacy is most apparent when the target tuple consists of bipartite graphs and the host graph $G$ is simply a $K_2$: For every given tuple of bipartite graphs $\mathcal{B}=(B_1,\dots,B_r)$, there exists some $b$ large enough such that $K_{b,b} \rightarrow \mathcal{B}$. This motivates us to consider the target tuple $(C_4,C_4)$ as the next natural target beyond the means of the method utilized for Theorems \ref{thm: triangles} and \ref{thm: GeneralCliques}. We prove that the basic lower bound (\ref{eq: rholowerbound}) is once again tight. 
\begin{theorem}\label{thm: QuadTheorem}
    Let $\mathcal{C}=(C_4,C_4)$, then $\Delta^*_{\mathcal{C}}(n) = \Theta(n^{1/3})$.
\end{theorem}
 The upper bound in Theorem \ref{thm: QuadTheorem} is of a different nature than the previous constructions as it boils down to a finite-geometric core. Theorems \ref{thm: QuadTheorem} and \ref{thm: GeneralCliques} motivate the interest in the parameter $\Delta_\mathcal{F}^*$ for a general tuple $\mathcal{F}$. With the next theorem we aim to lure further investigation into this parameter for more general graph tuples. To avoid technicalities , we refer the reader to Definition \ref{def:nicegraphs} while going through the next theorem; the main take-away however is that asymptotically almost all graphs $J$ have sublinear $\Delta^*_{(J,J)}$. 
 \begin{theorem}\label{thm: GeneralTuple}
     Let $J$ be a nice graph and $\mathcal{J}=(J,J)$. There exists a constant $\eta =\eta_J>0$ such that 
     $\Delta^*_\mathcal{J}(n) \leq O(n^{1-\eta})$. Furthermore, if $\mathcal{F}= (F_1,\dots,F_r)$ where $F_1,\dots,F_r$ are trees of the same order, then $\Delta^*_\mathcal{F}(n)=O_{\mathcal{F}}(1)$.
 \end{theorem}

 \medskip
 
Before we delve into the main body of the paper, let us recall some basic notation. For a finite simple graph $G$, we write $V(G)$, $v(G)$, $E(G)$, $e(G)$, $\compl{G}$, and $G[S]$ for its vertex set, order, edge set, size, complement, and the subgraph induced by a given set $S \subseteq V(G)$, respectively.
Throughout, we will assume that all graphs have at least one vertex.
For an edge coloring $\chi$ of a graph $H$, $\Aut_\chi(H)$ denotes the subgroup of graph automorphisms $\Aut(H)$ that fixes each color class.
For a finite simple graph $F$ and an integer $t \ge 1$, the \emph{$t$-blowup} $\blowup{F}{t}$ has vertex set $V(F) \times [t]$, with $(a,\alpha)$ and $(b,\beta)$ adjacent if and only if $ab \in E(F)$.
We may index the copies by any set of size $t$. The strong tensor product of two graphs $G_1 \underset{\bar{}}{\otimes}G_2$ has vertex set $V(G_1)\times V(G_2)$ and two vertices $(u_1,v_1),(u_2,v_2)$ are adjacent if either $u_1u_2\in E(G_1)$ and $v_1v_2\in E(G_2)$ or $u_1=u_2$ and $v_1v_2\in E(G_2)$.

For a simple graph $G$, let
\[
    \Eloop{G} \eqdef E(G) \cup \big\{ \{x\} \mid x \in V(G) \big\}
    \mathand
    \Earcs{G} \eqdef \{(x,y), (y,x) : xy \in \Eloop{G}\}
\]
denote the \emph{loop completion} of its edge set and the set of all orientations of all edges and loops.
Note that $\Nloop{G}{x}=N_G(x)\cup\{x\}$ and $(x,x) \in \Earcs{G}$ for all $x \in V(G)$. For a vertex $v$ in a graph $G$, we write $d_G(v)$ for the degree of $v$ in $G$ and $\Delta(G)$ for the maximum degree of a vertex in $G$. We denote by $\omega(G)$ the clique number of $G$. If $G$ is a graph, $v \in V(G)$ and a coloring of the edges of $G$ using a palette $\mathcal{C}$ of colors is known from the context and $a \in \mathcal{C}$, we denote by $N^{a}_G(v)$  the neighbours of $v$ in $G$ connected to $v$ by an edge of color $a$, and set $d^{a}_G(v)=|N^{a}_G(v)|$.

\medskip

We start with the proof of Theorem \ref{thm: triangles} in Section \ref{sec: Triangles}. Here we present the basic construction in an illustrative and concrete manner. In Section \ref{sec: GeneralClique}, we prove Theorem \ref{thm: GeneralCliques}, where the construction is introduced in a more abstract fashion intended to reflect the full generality of the new asymmetric graph product at the heart of the construction. We prove Theorem \ref{thm: QuadTheorem} in Section \ref{sec: Quadrilaterals}, and Theorem \ref{thm: GeneralTuple} in Section \ref{sec: GeneralSublinear}. We finish with the concluding remarks in Section \ref{sec: conclusion}. The reader is encouraged to parse through Section \ref{sec: GeneralClique} with the pictures from Section \ref{sec: Triangles} in mind.

\section{Warm Up: Triangles}\label{sec: Triangles}
In the next subsection we collect some technical preliminaries needed for the proofs in Sections \ref{sec: Triangles} and \ref{sec: GeneralClique}. These technical statements do not lie in the core of the argument so the impatient reader can skip to the subsection after.
\subsection{Technical Preliminaries}

 The first lemma allows us to extend our construction of graphs with specific orders to graphs of arbitrary order $n$ while keeping control of the maximum degree. 

\begin{lemma} \label{lem:gaps}
    Let $\mathcal{K}=(K_{t_1},\dots,K_{t_r})$ where $t_i \geq 3$ for all $i \in [r]$. Let $C$ be an arbitrary but fixed integer. Then
    \[
        \Delta^*_{\mathcal{K}}(n+C) \leq \Delta^*_{\mathcal{K}}(n)+C
    \]
\end{lemma}
\begin{proof}
    Choose $G \coarrow \mathcal{K}$ of order $n$ with $\Delta(G) = \Delta^*_{\mathcal{K}}(n)$ and consider the graph $G'$ obtained by blowing up an arbitrary but fixed vertex $v$ to an independent set $X$ of order $C+1$. Since every clique in $G'$ contains at most one vertex from $X$, any coloring $\chi$ of $E(G)$ Ramsey with respect to $\mathcal{K}$ can be extended to a coloring $\chi'$ of $E(G')$ Ramsey to $\mathcal{K}$ by letting $\chi'(ux) = \chi(uv)$ for all $x \in X$ and $u \not \in X$. We conclude that $G \not \rightarrow \mathcal{K}$ implies $G' \not \rightarrow \mathcal{K}$.
    Moreover, $\Delta(G') \le \Delta(G) + C$.
    Any $uv \notin E(G')$ with $\{u,v\} \nsubseteq X$ forces $G' + uv \arrows \mathcal{K}$, so any additional edges of a co-critical completion $G'' \supseteq G'$ need to live in $X$.
    Vertices outside $X$ gain at most $C$ neighbors when passing from $G$ to $G''$, while each vertex in $X$ has at most $\Delta(G)$ neighbors outside $X$ and at most $C$ inside $X$.
    Hence $\Delta(G'') \le \Delta(G)+C$.
\end{proof}
The next proposition provides the numerical means to apply Lemma \ref{lem:gaps} to our constructions.
\begin{proposition}\label{prop: squareapprox}
    For every fixed positive integer $C'$ and every sufficiently large positive integer $n$, there exist positive integers $n_1$ and $n_2$ such that 
    \[n-O(n^{1/4}) \leq C'n_1n_2 \leq n\]
    and for $i \in \{1,2\}$, we have $C'n_i \leq \sqrt{C'n}+O(n^{1/4})$ where the $O$ might depend on $C'$.
\end{proposition}

\begin{proof}
    Set $a= \bigg\lceil\sqrt{\frac{n}{C'} }\bigg\rceil$ and $b= \bigg\lceil \sqrt{a^2-\frac{n}{C'}}\bigg\rceil$, then $a^2-\frac{n}{C'}=O(n^{1/2})$ and therefore $b = O(n^{1/4})$. Now set $n_1=a-b$ and $n_2=a+b$. We note that
    $b^2=a^2-\frac{n}{C'}+O(n^{1/4})$,
    and therefore $C'n_1n_2=C'(a^2-b^2)\geq n - O_{C'}(n^{1/4})$. Finally, $C'n_1 \leq C' n_2 = C'a+C'b\leq\sqrt{C'n}+O_{C'}(n^{1/4}).$
\end{proof}

\subsection{Proof of Theorem \ref{thm: triangles}}

We start the proof of Theorem \ref{thm: triangles} with the lower bound. We tweak the proof of Inequality~\eqref{eq: rholowerbound} slightly to obtain a good constant factor.

\begin{figure}[htbp]
    \centering
    \begin{center}
\resizebox{0.8\textwidth}{!}{%
\begin{tikzpicture}[
    vertex/.style={
        circle, fill=black,
        inner sep=0pt, minimum size=4pt
    },
    kedge/.style={
        black, line width=0.8pt
    },
    match/.style={
        black!70, densely dotted, line width=0.75pt
    },
    vertex label/.style={
        font=\scriptsize, inner sep=1pt, fill=white
    }
]

%------------------------------------------------
% Bounding box
%------------------------------------------------
\path[use as bounding box] (0,-3.2) rectangle (17,4.3);

%------------------------------------------------
% PARAMETERS
%------------------------------------------------
\def\rK{1.0}        % radius of each K5
\def\sepX{4.0}      % horizontal separation inside each 3-copy figure
\def\sepY{3.4}      % vertical separation inside each 3-copy figure

% Left figure center anchors
\coordinate (LUc) at (2.6,0.0);   % U-copy
\coordinate (LVc) at (6.6,0.0);   % V-copy
\coordinate (LWc) at (4.6,3.46);  % W-copy (equilateral position)

% Right figure center anchors
\coordinate (RUc) at (10.4,0.0);  % U-copy
\coordinate (RVc) at (14.4,0.0);  % V-copy
\coordinate (RWc) at (12.4,3.46); % W-copy (equilateral position)

%------------------------------------------------
% A helper: place vertices of a tilted K5
% Same orientation everywhere so relative positions match
%------------------------------------------------
\foreach \i/\pos in {
    0/right,
    1/below,
    2/below left,
    3/above left,
    4/above
}{
    % Left side: U,V,W
    \node[vertex,label={[vertex label]\pos:$u_{\i}$}]
        (LU\i) at ($(LUc)+({-72*\i}:\rK)$) {};
    \node[vertex,label={[vertex label]\pos:$v_{\i}$}]
        (LV\i) at ($(LVc)+({-72*\i}:\rK)$) {};
    \node[vertex,label={[vertex label]\pos:$w_{\i}$}]
        (LW\i) at ($(LWc)+({-72*\i}:\rK)$) {};

    % Right side: U,V,W
    \node[vertex,label={[vertex label]\pos:$u_{\i}$}]
        (RU\i) at ($(RUc)+({-72*\i}:\rK)$) {};
    \node[vertex,label={[vertex label]\pos:$v_{\i}$}]
        (RV\i) at ($(RVc)+({-72*\i}:\rK)$) {};
    \node[vertex,label={[vertex label]\pos:$w_{\i}$}]
        (RW\i) at ($(RWc)+({-72*\i}:\rK)$) {};
}

%------------------------------------------------
% Draw all six K5's
% Each K5 = pentagon edges + pentagram edges
%------------------------------------------------
\foreach \i in {0,...,4}{
    \pgfmathtruncatemacro{\j}{mod(\i+1,5)}
    \pgfmathtruncatemacro{\k}{mod(\i+2,5)}

    \foreach \P in {LU,LV,LW,RU,RV,RW}{
        \draw[kedge] (\P\i) -- (\P\j);
        \draw[kedge] (\P\i) -- (\P\k);
    }
}

%------------------------------------------------
% LEFT FIGURE:
% connect v_i-u_i, u_i-w_i, w_i-v_i
%------------------------------------------------

% v_i -- u_i  (bottom pair)
\foreach \i in {0,...,4}{
    \draw[match] (LU\i) to[out=8,in=172] (LV\i);
}

% u_i -- w_i  (left diagonal pair)
\foreach \i in {0,...,4}{
    \draw[match] (LU\i) to[out=62,in=238] (LW\i);
}

% w_i -- v_i  (right diagonal pair)
\foreach \i in {0,...,4}{
    \draw[match] (LW\i) to[out=302,in=118] (LV\i);
}

%------------------------------------------------
% RIGHT FIGURE:
% connect v_i-u_i, u_i-w_{i+1}, w_i-v_{i+2}
% mod 5
%------------------------------------------------

% v_i -- u_i
\foreach \i in {0,...,4}{
    \draw[match] (RU\i) to[out=8,in=172] (RV\i);
}

% u_i -- w_{i+1}
\foreach \i in {0,...,4}{
    \pgfmathtruncatemacro{\ip}{mod(\i+1,5)}
    \draw[match] (RU\i) to[out=62,in=238] (RW\ip);
}

% w_i -- v_{i+2}
\foreach \i in {0,...,4}{
    \pgfmathtruncatemacro{\ipp}{mod(\i+2,5)}
    \draw[match] (RW\i) to[out=302,in=118] (RV\ipp);
}

%------------------------------------------------
% Middle "twist" indicator
%------------------------------------------------

\node[font=\small] at (4.6,-2.6) {($a_2$) Not Twisted};
\node[font=\small] at (12.4,-2.6) {($b_2$) Twisted};
\end{tikzpicture}%
}
\end{center}
    \caption{($a_2$) is the strong tensor product $K_3 \underset{\bar{}}{\otimes}K_5$ (isomorphic to a $3$\textit{-blowup of a $K_5$}) with the $3$ missing matchings being $\{u_iw_i\}_i$, $\{u_iv_i\}_i$, and $\{v_iw_i\}_i$. The right-hand side is no longer the strong tensor product. It represents a less uniform choice of non-matchings.}
    \label{fig:twistedtriangle}
\end{figure}
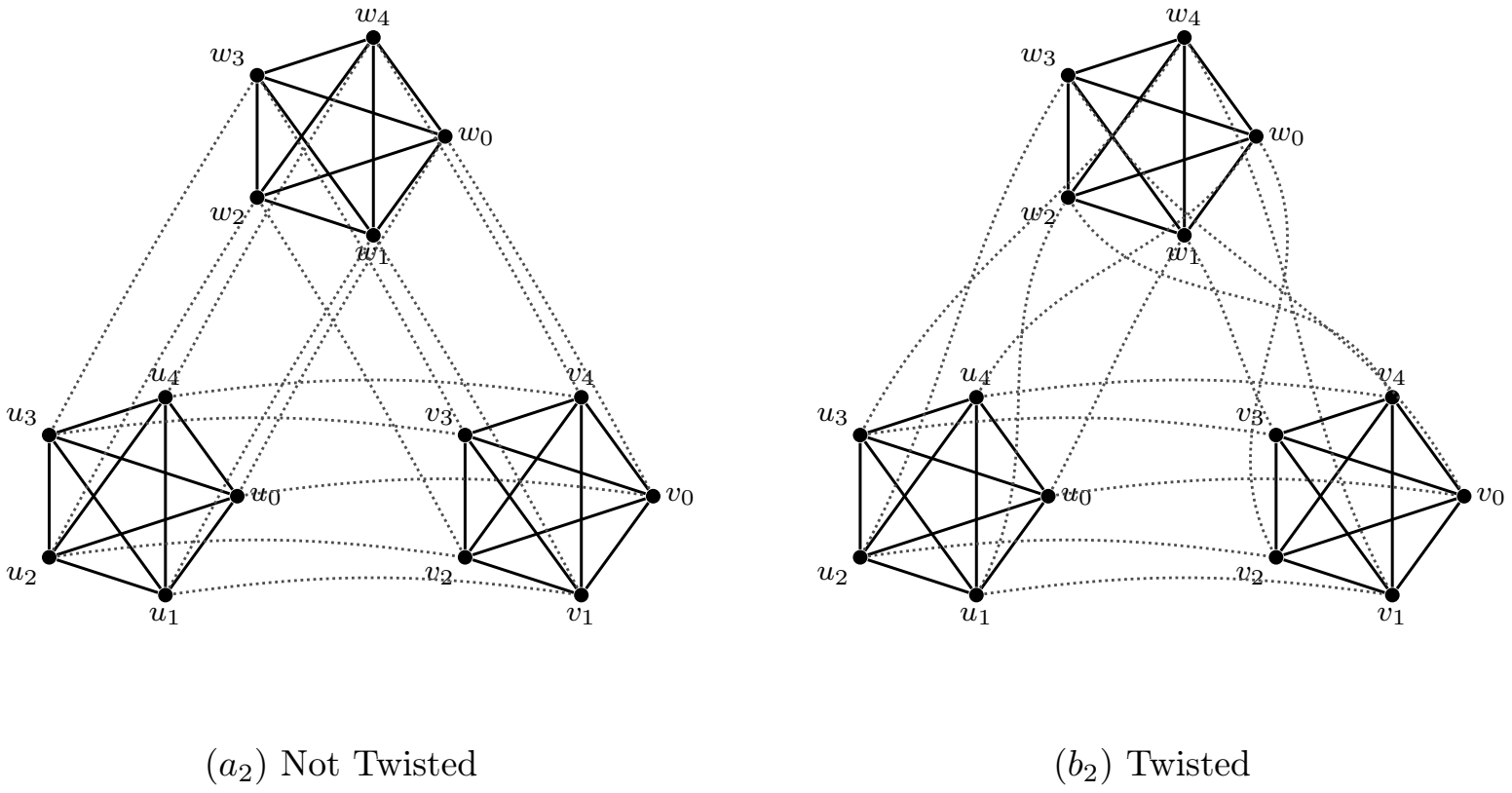

\begin{claim}
    If $\mathcal{T}=(K_3,K_3)$ then $\Delta^*_\mathcal{T}(n) \geq 2\sqrt{n-1}-1.$
\end{claim}
\begin{proof}
Suppose $G \coarrow \mathcal{T}$ has order $n$. Fix a red-blue Ramsey coloring of $E(G)$ with respect to $\mathcal{T}$ and set
    \[
        d \eqdef \min_{u\in V(G)}\min\{d_G^{\mathrm{red}}(u),d_G^{\mathrm{blue}}(u)\}.
    \]
   Exchanging colors if necessary, choose $u_0\in V(G)$ with $d_G^{\mathrm{red}}(u_0)=d$.
    For every $v\in V(G)$, we have
    \(
      d_G^{\mathrm{red}}(v)\leq \Delta(G)-d.
    \)
    By co-criticality, adding any non-edge $u_0v$ in red creates a red triangle. Hence
    \[
      V(G)\setminus\bigl(N_G(u_0)\cup\{u_0\}\bigr)
      \subseteq
      \bigcup_{w\in N_G^{\mathrm{red}}(u_0)}
      \bigl(N_G^{\mathrm{red}}(w)\setminus\{u_0\}\bigr).
    \]
    Consequently,
    \begin{align*}
      n-1
      \leq d_G(u_0) + \sum_{w\in N_G^{\mathrm{red}}(u_0)}\bigl(d_G^{\mathrm{red}}(w)-1\bigr)
      \leq \Delta(G) +d \, (\Delta(G)-d-1)
      \leq \frac{(\Delta(G)+1)^2}{4}.
    \end{align*}
    Where the last inequality is simply a quadratic optimization. Rearranging gives the desired lower bound
    \(
        \Delta(G)\geq 2\sqrt{n-1}-1.
    \)
    
\end{proof}
We may now divert our attention to the upper bound in Theorem \ref{thm: triangles}. We start with the folklore fact that $K_5 \not \rightarrow \mathcal{T}$. Identifying the vertices of $K_5$ with $\mathbb{Z}_5$, we define a coloring $\chi_{\pentagon}$ of $E(K_5)$ as follows: $\chi_\pentagon (ij)=\text{red}$ if $i-j =\pm 1 \mod 5$ and blue otherwise. This is the standard Ramsey coloring of $K_5$ where each color class is a $C_5$. We recall that a blow-up of $K_5$ does not arrow $\mathcal{T}$ (see Figure \ref{fig:pentagon}.) In Figure \ref{fig:pentagon} ($b_1$), we perceive the $2$\textit{-blowup} of $K_5$ as the strong tensor product  $K_2 \underset{\bar{}}{\otimes} K_5$ (\cite{GarmanRingeisenWhite1976}). We choose to extend this perspective and work with the following framework: A graph $G$ consisting of vertex disjoint copies of $K_5$ where some pairs (governed by an auxiliary graph $A$) of these copies are connected via a complete bipartite graph minus a matching. Figure \ref{fig:pentagon} ($b_1$) depicts the simplest case when the auxiliary graph is simply a $K_2$. We depart from the strong tensor product by adding a layer of freedom in the choice of the missing matchings. Figure \ref{fig:twistedtriangle} showcases two examples where the auxiliary graph $A$ is fixed ($A=K_3$) but two different sets of matchings were chosen and the result is two fundamentally different graphs: The graph in ($a_2$) is the $3$\textit{-blowup} of $K_5$ while the graph in ($b_2$) contains a $K_6$. Our proof will balance between two components: The choice of the auxiliary graph $A$ and the choice of matchings between pairs of copies of $K_5$.

\begin{figure}[htbp]
    \centering
    \begin{center}
\resizebox{0.8\textwidth}{!}{%
\begin{tikzpicture}[
    vertex/.style={
        circle, fill=black,
        inner sep=0pt, minimum size=4pt
    },
    block/.style={
        circle, draw=black, fill=white,
        minimum size=12mm, inner sep=0pt,
        line width=0.7pt
    },
    block red/.style={red, line width=1.6pt},
    block blue/.style={blue, line width=1.6pt},
    red edge/.style={red, line width=1pt},
    blue edge/.style={blue, line width=1pt},
    matching/.style={
        black!65, densely dotted, line width=0.65pt
    },
    vertex label/.style={
        font=\scriptsize, inner sep=1pt, fill=white
    }
]

% Overall dimensions
\path[use as bounding box] (0,-2.8) rectangle (15,2.8);

% ==========================================
% LEFT SIDE: FIVE CIRCULAR BLOCKS
% ==========================================

\coordinate (BC) at (3,0);

% Same tilt/orientation as the K_5 figures on the right
\foreach \i in {0,...,4} {

    \node[block] (B\i)
        at ($(BC)+({-72*\i}:1.95)$) {};

    \node[vertex,
        label={[vertex label]above:$v_{\i}$}]
        at ($(B\i.center)+(-0.25,-0.10)$) {};

    \node[vertex,
        label={[vertex label]above:$u_{\i}$}]
        at ($(B\i.center)+(0.25,-0.10)$) {};
}

% ==========================================
% MIDDLE: ISOMORPHISM SYMBOL
% ==========================================

\node[font=\Huge] at (6.75,0) {$=$};

% ==========================================
% RIGHT SIDE: TWO COPIES OF K_5
% ==========================================

\coordinate (UC) at (9,0);
\coordinate (VC) at (13.2,0);

\foreach \i/\pos in {
    0/right,
    1/below,
    2/below left,
    3/above left,
    4/above
} {

    \node[vertex,
        label={[vertex label]\pos:$u_{\i}$}]
        (U\i) at ($(UC)+({-72*\i}:1.4)$) {};

    \node[vertex,
        label={[vertex label]\pos:$v_{\i}$}]
        (V\i) at ($(VC)+({-72*\i}:1.4)$) {};
}

% ==========================================
% DRAW EDGES
% ==========================================

\begin{scope}[on background layer]

    % Left-side red/blue edges between circular blocks
    \foreach \i in {0,...,4} {
        \pgfmathtruncatemacro{\j}{mod(\i+1,5)}
        \pgfmathtruncatemacro{\k}{mod(\i+2,5)}

        \draw[block red] (B\i) -- (B\j);
        \draw[block blue] (B\i) -- (B\k);
    }

    % Dotted matching edges
    \foreach \i in {0,...,4} {
        \draw[matching] (U\i) -- (V\i);
    }

    % Extra edges from u_0 to v_j
    \draw[red edge]
        (U0) to[out=-52,in=190] (V1);

    \draw[red edge]
        (U0) to[out=52,in=170] (V4);

    \draw[blue edge]
        (U0) to[out=-20,in=145] (V2);

    \draw[blue edge]
        (U0) to[out=20,in=215] (V3);

    % Internal edges of the two K_5's
    \foreach \i in {0,...,4} {

        \pgfmathtruncatemacro{\j}{mod(\i+1,5)}
        \pgfmathtruncatemacro{\k}{mod(\i+2,5)}

        \foreach \P in {U,V} {
            \draw[red edge] (\P\i) -- (\P\j);
            \draw[blue edge] (\P\i) -- (\P\k);
        }
    }

\end{scope}
\node[font=\small] at (3.5,-2.8) {($a_1$)};
\node[font=\small] at (11,-2.8) {($b_1$)};
\end{tikzpicture}%
}
\end{center}
    \caption{($a_1$) shows the extension of $\chi_{\pentagon}$ in a blow-up of $K_5$. The dotted (non)matching in ($b_1$) reflects the edges not present in the blowup. Note that $u_iv_j$ has the same color as $v_iv_j$. Many cross edges have been omitted for clarity.}
    \label{fig:pentagon}
\end{figure}
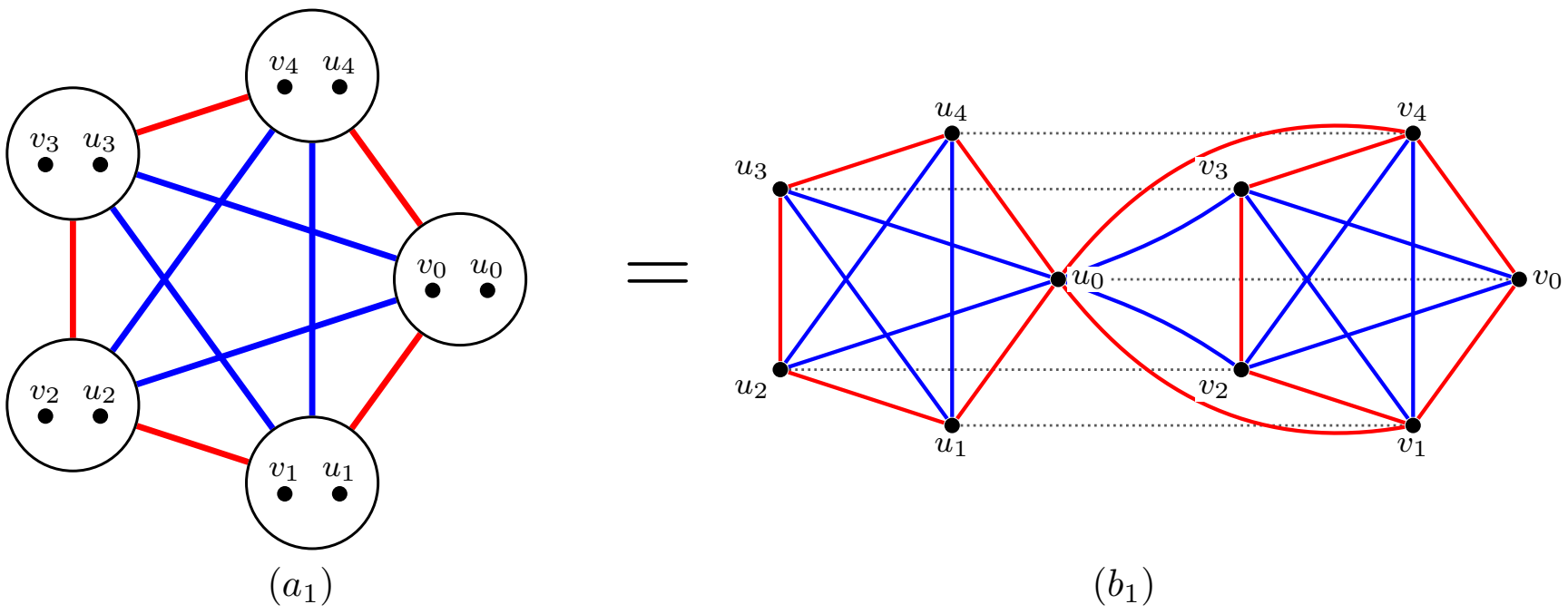

\begin{definition}[Rook Graph]\label{def: rook} Given two positive integers $n_1$ and $n_2$, the \textit{Rook graph} $R_{n_1 \times  n_2}$ has vertex set $[n_1]\times[n_2]$ and two distinct vertices $(a_1,b_1),(a_2,b_2)$ are adjacent if and only if $a_1=a_2$ or $b_1=b_2$. We define the graph $A^k_{n_1 \times n_2}$ to be the $k$\textit{-blowup} of $R_{n_1 \times n_2}$, and denote $A_{n_1 \times n_2}=A^3_{n_1 \times n_2}$.
    
\end{definition}

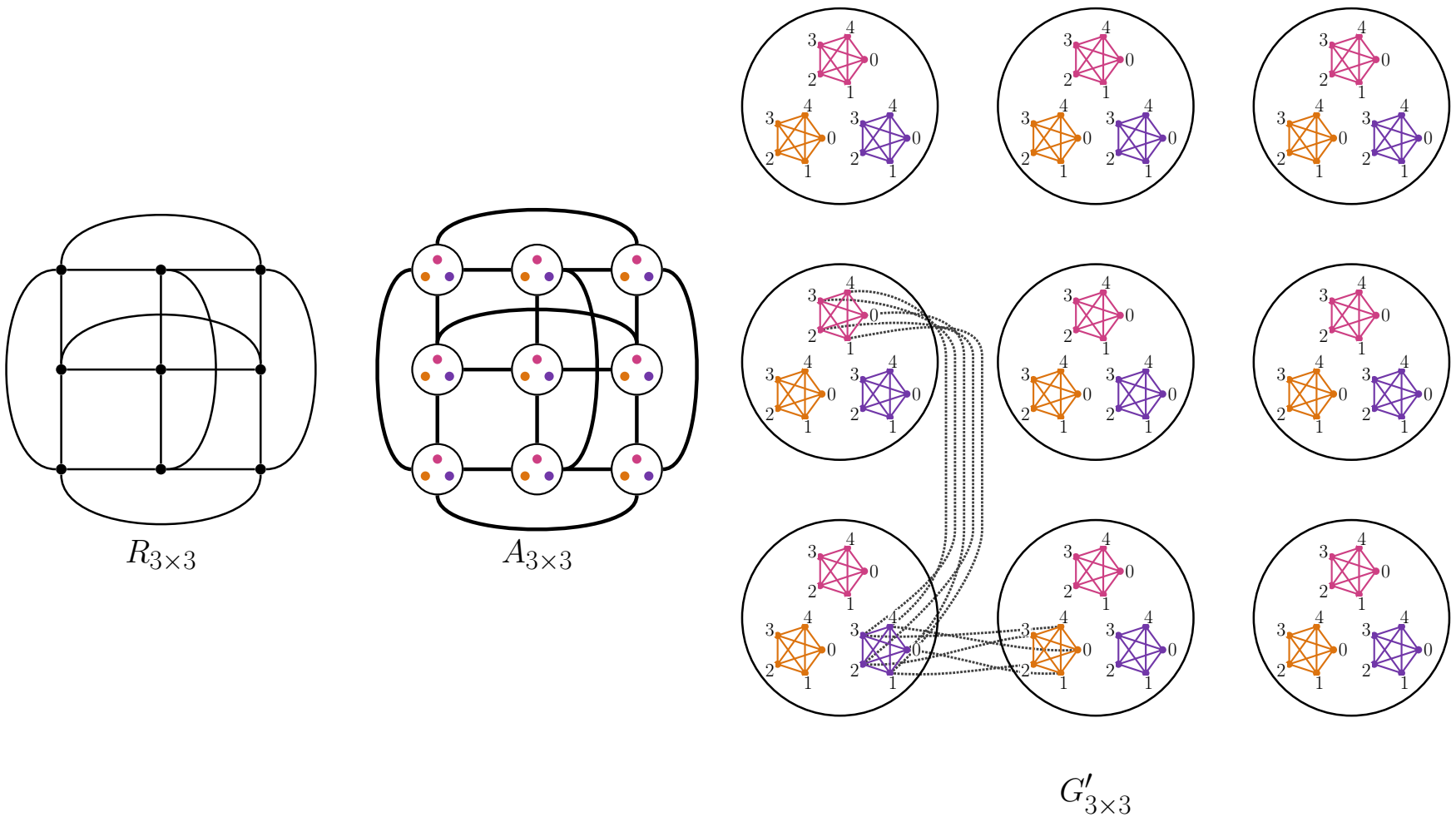
\begin{figure}[htbp]
    \centering
    \begin{center}
\resizebox{0.8\textwidth}{!}{%

\begin{tikzpicture}[
  x=1cm,y=1cm,
  line cap=round,line join=round,
  rook/.style={black,line width=1.6pt},
  thick rook/.style={black,line width=2.8pt},
  small block/.style={circle,draw=black,fill=white,minimum size=1.34cm,inner sep=0pt,line width=1.4pt},
  large block/.style={circle,draw=black,minimum size=5.20cm,inner sep=0pt,line width=1.6pt},
  rook dot/.style={circle,fill=black,minimum size=8pt,inner sep=0pt},
  colour dot/.style={circle,minimum size=7pt,inner sep=0pt},
  kdot/.style={circle,minimum size=5.5pt,inner sep=0pt},
  klabel/.style={font=\fontsize{15}{17}\selectfont,inner sep=0.5pt,outer sep=0pt,text=black,fill=white},
  panel label/.style={font=\fontsize{32}{36}\selectfont},
  match/.style={black!75,densely dotted,line width=1.8pt}
]
\definecolor{rookpurple}{RGB}{113,55,168}
\definecolor{rookorange}{RGB}{220,115,15}
\definecolor{rookpink}{RGB}{205,63,131}

% Panel allocation: 0--10, 10--20, 20--40.
% Each panel has independent local coordinates.
\path[use as bounding box] (0,-0.25) rectangle (40,19.1);

% Draw a rook graph on an existing square array of nodes named #1xy.
% #2 = edge style, #3 = grid spacing, #4 = wrap offset (in cm).
% Middle-row/column wrap edges use the open corridors of the grid.
\def\RookEdges#1#2#3#4{%
  \foreach \y in {0,1,2}{
    \draw[#2] (#10\y) -- (#11\y) -- (#12\y);
  }
  \foreach \x in {0,1,2}{
    \draw[#2] (#1\x0) -- (#1\x1) -- (#1\x2);
  }
  % Bottom row: below; middle and top rows: above.
  \foreach \y/\sgn in {0/-1,1/1,2/1}{
    \draw[#2] (#10\y) .. controls
      ($(#10\y.center)+(0,{\sgn*#4})$) and
      ($(#12\y.center)+(0,{\sgn*#4})$) .. (#12\y);
  }
  % Left column: left; middle and right columns: right.
  \foreach \x/\sgn in {0/-1,1/1,2/1}{
    \draw[#2] (#1\x0) .. controls
      ($(#1\x0.center)+({\sgn*#4},0)$) and
      ($(#1\x2.center)+({\sgn*#4},0)$) .. (#1\x2);
  }
}

% ============================================================
% PANEL 1: R_{3,3}
% ============================================================
\begin{scope}[shift={(5,9.3)}]
  \foreach \x in {0,1,2}{
    \foreach \y in {0,1,2}{
      \node[rook dot] (R\x\y) at ({2.65*(\x-1)},{2.65*(\y-1)}) {};
    }
  }
  \begin{scope}[on background layer]
    \RookEdges{R}{rook}{2.65}{1.90}
  \end{scope}
\end{scope}
\node[panel label] at (5,4.35) {$R_{3\times 3}$};

% ============================================================
% PANEL 2: A_{3,3}
% ============================================================
\begin{scope}[shift={(15,9.3)}]
  \foreach \x in {0,1,2}{
    \foreach \y in {0,1,2}{
      \node[small block] (S\x\y) at ({2.65*(\x-1)},{2.65*(\y-1)}) {};
      \node[colour dot,fill=rookpurple] at ($(S\x\y.center)+(0.32,-0.18)$) {};
      \node[colour dot,fill=rookorange] at ($(S\x\y.center)+(-0.32,-0.18)$) {};
      \node[colour dot,fill=rookpink] at ($(S\x\y.center)+(0,0.27)$) {};
      \node[klabel] at ($(S\x\y.center)+(0.32,0.04)$) {};
      \node[klabel] at ($(S\x\y.center)+(-0.32,0.04)$) {};
      \node[klabel] at ($(S\x\y.center)+(0,0.49)$) {};
    }
  }
  % The filled circles also mask any path that runs behind them.
  \begin{scope}[on background layer]
    \RookEdges{S}{thick rook}{2.65}{1.90}
  \end{scope}
\end{scope}
\node[panel label] at (15,4.35) {$A_{3\times 3}$};

% ============================================================
% PANEL 3: expanded blocks
% (row,column), with the first row at the bottom.
% ============================================================
\begin{scope}[shift={(23.05,2.7)}]
  \foreach \r in {1,2,3}{
    \foreach \c in {1,2,3}{
      \node[large block] (C\r\c) at ({6.8*(\c-1)},{6.8*(\r-1)}) {};
    }
  }

  % #1= unique prefix, #2 = coordinate of centre, #3 = colour.
  % Use polar coordinates to keep the graph and its labels disjoint.
  \def\DrawKFive#1#2#3{%
    \foreach \i in {0,...,4}{
      \coordinate (#1-v\i) at ($(#2)+({-72*\i}:0.65)$);
    }
    \foreach \i in {0,...,4}{
      \pgfmathtruncatemacro{\j}{mod(\i+1,5)}
      \pgfmathtruncatemacro{\k}{mod(\i+2,5)}
      \draw[#3,line width=1.35pt] (#1-v\i) -- (#1-v\j);
      \draw[#3,line width=1.35pt] (#1-v\i) -- (#1-v\k);
    }
    \foreach \i in {0,...,4}{
      \node[kdot,fill=#3] at (#1-v\i) {};
      \node[klabel] at ($(#2)+({-72*\i}:0.91)$) {\i};
    }
  }

    % Prepare the centres and draw three K5's in every large circle.
  \foreach \r in {1,2,3}{
    \foreach \c in {1,2,3}{
      \coordinate (P\r\c-c) at ($(C\r\c.center)+(1.13,-0.85)$);
      \coordinate (O\r\c-c) at ($(C\r\c.center)+(-1.13,-0.85)$);
      \coordinate (T\r\c-c) at ($(C\r\c.center)+(0,1.24)$);
      \DrawKFive{P\r\c}{P\r\c-c}{rookpurple}
      \DrawKFive{O\r\c}{O\r\c-c}{rookorange}
      \DrawKFive{T\r\c}{T\r\c-c}{rookpink}
    }
  }

  % Horizontal matching: i -> i+1 mod 5.
  % The five paths use the gap between C11 and C12.
  \begin{scope}[on background layer]
    \foreach \i in {0,...,4}{
      \pgfmathtruncatemacro{\j}{mod(\i+1,5)}
      \draw[match] (P11-v\i) .. controls
        ($(P11-v\i)+(1.45,-0.12)$) and ($(O12-v\j)+(-1.45,-0.12)$)
        .. (O12-v\j);
    }

    % Vertical matching: i -> i. The paths go around the right
    % side of C21, and enter it beside its pink K5, not below.
    \foreach \i/\lane in {0/3.30,1/3.78,2/3.54,3/3.06,4/2.82}{
      \pgfmathsetmacro{\approach}{8.15+0.12*(\lane-3.30)}
      \draw[match] (P11-v\i)
        .. controls ($(P11-v\i)+(0.85,0.65)$) and (\lane,1.25) .. (\lane,2.35)
        -- (\lane,6.95)
        .. controls (\lane,\approach) and ($(T21-v\i)+(1.05,0.18)$)
        .. (T21-v\i);
    }
  \end{scope}
\end{scope}
\node[panel label] at (29.85,-2) {$G'_{3\times 3}$};
\end{tikzpicture}

} 
\end{center}
    \caption{The relevant graphs in our construction. Note that the $K_5$'s are colored purple, orange, and pink purely to reflect whether their index is $1$, $2$, or $3$. The dotted matchings  represent the only missing edges between the corresponding copies of $K_5$. The missing matchings along vertical lines are uniform, while the missing matchings along horizontal lines are twisted.}
    \label{fig:Gprime}
\end{figure}

One may picture the vertices of the graph lying on the $[n_1]\times[n_2]$ lattice where a vertex $(a,b)$ is represented as a point on the lattice with row $a$ and column $b$. Two distinct vertices are adjacent if they are on the same row or the same column. The graph $R_{n_1\times n_2}$ and its blowups are relevant in the next section as well, while $A_{n_1\times n_2}$ will be our ``auxiliary'' graph for this section.
\begin{definition}[$G'_{n_1\times n_2}$]\label{def: G'}
    Given positive integers $n_1,n_2$ we define the graph $G'_{n_1\times n_2}$ as follows:  $V(G'_{n_1\times n_2})= [n_1]\times [n_2]\times[3]\times\mathbb{Z}_5$, and
         \[   
(a_1,b_1,i_1,j_1)\sim_{G'_{n_1\times n_2}} (a_2,b_2,i_2,j_2) = \begin{cases}
   \text{I} \:\:\:\:\:\: b_1=b_2, \:\:\: a_1\neq a_2, \:\:\: j_1\neq j_2, \text{ or} \\
    \text{II}\:\:\:\:a_1=a_2, \:\:\: b_1 \neq b_2, \:\:\: j_1 \neq j_2 +i_1-i_2, \text{ or} \\
    \text{III} \:\:\:a_1=a_2, \:\:\: b_1=b_2, \:\:\: i_1=i_2, \:\:\: j_1\neq j_2,
\end{cases}
        \]
   
\end{definition}
where addition is taken modulo $5$.
Please refer to Figure \ref{fig:Gprime} for an illustration. A vertex $(a,b,i,j)$ is determined by its lattice coordinates $(a,b)$ (row,column) pinning down the circle containing it, the index $i \in [3]$ determines whether it belongs to the purple, pink, or orange $K_5$, and the index $j$ pins down the specific vertex of the $K_5$. Note that the missing matchings along vertical lines are not twisted, but the missing matchings along horizontal lines are twisted.  

Next, we take the first step towards co-criticality:
\begin{lemma}\label{lem: RamseyColoringExistance}
    For all positive integers $n_1$ and $n_2$, $G'_{n_1 \times n_2}\not\rightarrow \mathcal{T}$.
\end{lemma}
\begin{proof}
    To establish the claim we need to provide a red-blue edge coloring of $G'_{n_1 \times n_2}$ containing no monochromatic triangle. We define the edge coloring $\tilde{\chi}_{\pentagon}$, which is simply an extension of $\chi_{\pentagon}$ over the graph $G'_{n_1 \times n_2}$, as follows:
    \[
\tilde{\chi}_{\pentagon}\bigl( (a_1,b_1,i_1,j_1),(a_2,b_2,i_2,j_2)\bigr)= \text{ red if }\begin{cases}
     \text{\ref{def: G'} I} & j_2-j_1 \in \{\pm1\}, \text{ or}\\
    \text{\ref{def: G'} II}  & j_2+i_1-i_2-j_1 \in \{\pm1\}, \text { or }\\
    \text{\ref{def: G'}  III } & j_2-j_1 \in \{\pm 1\}.
\end{cases}
    \]
     And color all other edges of $G'_{n_1\times n_2}$ blue. Suppose there exists a monochromatic triangle $uvw$ under the coloring scheme $\tilde{\chi}_\pentagon$. Let $C_u,C_v,C_w$ be the (not necessarily distinct) copies of $K_5$ containing $u,v,w$ respectively, where $C_k=(a_k,b_k,i_k,-)$ for $k \in \{u,v,w\}$. If $C_u,C_v,C_w$ are distinct then $(a_u,b_u),(a_v,b_v),(a_w,b_w)$ is a triangle in $R_{n_1\times n_2}$. This implies that either $a_u=a_v=a_w=:a$ or $b_u=b_v=b_w=:b$ as every clique in the Rook graph lives entirely in one row or one column. However, by the rules above $G'_{n_1\times n_2}[C_u\cup C_v \cup C_w]$ is then a $3$\textit{-blowup} of $K_5$ and the restriction of $\tilde{\chi}_\pentagon$ on $C_u \cup C_v \cup C_w$ is (the unique) Ramsey coloring that is the extension of $\chi_\pentagon$ as in Figure \ref{fig:pentagon}. If $C_u,C_w,C_v$ are not distinct, then $G'_{n_1\times n_2}[C_u\cup C_v \cup C_w]$ is either a $K_5$ or a $2$\textit{-blowup} of $K_5$ and the restriction of $\tilde{\chi}_\pentagon$ is yet again the unique  Ramsey coloring.
     
\end{proof}

We will need the following standard fact about Ramsey colorings of $K_5$.
\begin{fact}\label{fct: PentagonUnique}
    Up to isomorphism, the coloring $\chi_\pentagon$ is the unique Ramsey coloring of $K_5$ with respect to $\mathcal{T}=(K_3,K_3)$.
\end{fact}

\begin{lemma}\label{lem: UniqueExtensions}
    Suppose $n_1,n_2$ are two positive integers such that $n_1,n_2>1$. Let $W$ be a copy of $K_5$ in $G'_{n_1\times n_2}$ of the sort $W=(a,b,i,-)$. If $\tau_1,\tau_2$ are two Ramsey colorings of $G'_{n_1\times n_2}$ with respect to $\mathcal{T}$ such that $\tau_1$ and $\tau_2$ coincide on $W$, then $\tau_1\equiv\tau_2$. 
\end{lemma}
\begin{proof}
 Let $W'=(a',b',i',-)$ be an arbitrary copy of $K_5$ in $G'_{n_1\times n_2}$. It is enough to prove that if $\tau_1|_{W'}=\tau_2|_{W'}$ then $\tau_1|_{W'\cup W''}=\tau_{2}|_{W' \cup W''}$ for every copy $W''$ of $K_5$ of the sort $(a'',b'',i'',-)$ where $(a'',b'')\sim_{R_{n_1\times n_2}}(a',b')$: Indeed, since $n_1,n_2>1$ the graph $G'_{n_1\times n_2}$ is connected and the observation follows by repeatedly applying the premise starting with $W'=W$. However, for every $u'' \in W''$, if $u' \in W'$ is the unique vertex coupled with $u''$ by a non-matching, then $(W'\cup \{u''\})-\{u'\}$ induces a $K_5$. By Fact \ref{fct: PentagonUnique}, $\tau_1$ and $\tau_2$ must agree on all edges with one end point $u''$ and the other endpoint in $W'$. Since $u'' \in W''$ was chosen arbitrarily, $\tau_1$ and $\tau_2$ must agree on all cross edges between $W'$ and $W''$. Given distinct vertices $u'',v'' \in W''$ and letting $u',v'$ be the unique vertices non-matched to $u'',v''$ in $W'$ respectively, we notice that $(W'-\{u',v'\})\cup \{u'',v''\}$ is a copy of $K_5$ where $\tau_1$ and $\tau_2$ agree everywhere except possibly  on the edge $u''v''$. Fact \ref{fct: PentagonUnique} again provides that $\tau_1$ and $\tau_2$ agree on all edges in $W'\cup W''$.
\end{proof}

Lemma \ref{lem: RamseyColoringExistance} guarantees the existence of Ramsey colorings in $G'_{n_1 \times n_2}$ and Lemma \ref{lem: UniqueExtensions} tells us that Ramsey colorings are determined by their restriction on any copy $W$ of $K_5$. The next lemma restricts Ramsey colorings of $G'_{n_1 \times n_2}$ even further by asserting that they must be exactly $\chi_\pentagon$ on every copy $W$ of $K_5$, up to color swapping. In other words, up to color swapping, $\tilde{\chi}_{\pentagon}$ is the unique Ramsey coloring of $G'_{n_1 \times n_2}$. 

\begin{figure}[htbp]
    \centering
    \resizebox{0.4\textwidth}{!}{%
\begin{tikzpicture}[
    x=1cm,y=1cm,
    line cap=round,line join=round,
    outercircle/.style={
        circle, draw=black, line width=0.9pt,
        minimum size=4.6cm, inner sep=0pt
    },
    kdot/.style={
        circle, fill=black, inner sep=0pt, minimum size=3.5pt
    },
    kedge/.style={
        black, line width=0.7pt
    },
    klab/.style={
        font=\scriptsize, fill=white, inner sep=0.4pt
    },
    copylab/.style={
        font=\small, fill=white, inner sep=1pt
    },
    match/.style={
        densely dotted, line width=0.95pt
    }
]

% ---------------------------------------------------------
% Large-circle centers:
% (1,1) bottom-left, (1,2) bottom-right,
% (2,1) top-left,    (2,2) top-right
% ---------------------------------------------------------
\coordinate (C11) at (0,0);
\coordinate (C12) at (7.0,0);
\coordinate (C21) at (0,7.0);
\coordinate (C22) at (7.0,7.0);

% Draw the 4 outer circles
\node[outercircle] at (C11) {};
\node[outercircle] at (C12) {};
\node[outercircle] at (C21) {};
\node[outercircle] at (C22) {};

% ---------------------------------------------------------
% Macro: Draw a tilted K5 with labels 0,1,2,3,4 clockwise
% #1 = prefix
% #2 = center coordinate
% ---------------------------------------------------------
\newcommand{\DrawKFive}[2]{%
    % vertex locations
    \foreach \i in {0,...,4}{
        \coordinate (#1-v\i) at ($(#2)+({-72*\i}:0.58)$);
    }
    % all K5 edges in black
    \foreach \i in {0,...,4}{
        \pgfmathtruncatemacro{\j}{mod(\i+1,5)}
        \pgfmathtruncatemacro{\k}{mod(\i+2,5)}
        \draw[kedge] (#1-v\i) -- (#1-v\j);
        \draw[kedge] (#1-v\i) -- (#1-v\k);
    }
    % vertices and labels
    \foreach \i in {0,...,4}{
        \node[kdot] at (#1-v\i) {};
        \node[klab] at ($(#2)+({-72*\i}:0.93)$) {$\i$};
    }
}

% ---------------------------------------------------------
% Macro: recolor a chosen edge blue
% ---------------------------------------------------------
\newcommand{\BlueEdge}[3]{%
    \draw[blue,line width=1.2pt] (#1-v#2) -- (#1-v#3);
}

% ---------------------------------------------------------
% Place 3 K5's in each circle:
% right = label 1
% left  = label 2
% top   = label 3
% ---------------------------------------------------------

% Circle (1,1)
\coordinate (P11c) at ($(C11)+( 1.02,-0.78)$); % right K5
\coordinate (O11c) at ($(C11)+(-1.02,-0.78)$); % left K5
\coordinate (T11c) at ($(C11)+( 0.00, 1.10)$); % top K5
\DrawKFive{P11}{P11c}
\DrawKFive{O11}{O11c}
\DrawKFive{T11}{T11c}

% Circle (1,2)
\coordinate (P12c) at ($(C12)+( 1.02,-0.78)$);
\coordinate (O12c) at ($(C12)+(-1.02,-0.78)$);
\coordinate (T12c) at ($(C12)+( 0.00, 1.10)$);
\DrawKFive{P12}{P12c}
\DrawKFive{O12}{O12c}
\DrawKFive{T12}{T12c}

% Circle (2,1)
\coordinate (P21c) at ($(C21)+( 1.02,-0.78)$);
\coordinate (O21c) at ($(C21)+(-1.02,-0.78)$);
\coordinate (T21c) at ($(C21)+( 0.00, 1.10)$);
\DrawKFive{P21}{P21c}
\DrawKFive{O21}{O21c}
\DrawKFive{T21}{T21c}

% Circle (2,2)
\coordinate (P22c) at ($(C22)+( 1.02,-0.78)$);
\coordinate (O22c) at ($(C22)+(-1.02,-0.78)$);
\coordinate (T22c) at ($(C22)+( 0.00, 1.10)$);
\DrawKFive{P22}{P22c}
\DrawKFive{O22}{O22c}
\DrawKFive{T22}{T22c}

% ---------------------------------------------------------
% Colored copy-labels 1,2,3 placed away from vertex labels
% ---------------------------------------------------------

% (1,1)
\node[copylab,text=mypurple] at ($(C11)+( 1.72,-1.2)$) {$1$};
\node[copylab,text=myorange] at ($(C11)+(-1.8,-0.65)$) {$2$};
\node[copylab,text=mypink]   at ($(C11)+( 0.00, 1.85)$) {$3$};

% (1,2)
\node[copylab,text=mypurple] at ($(C12)+( 1.72,-0.60)$) {$1$};
\node[copylab,text=myorange] at ($(C12)+(-1.15,-1.60)$) {$2$};
\node[copylab,text=mypink]   at ($(C12)+( 0.00, 1.85)$) {$3$};

% (2,1)
\node[copylab,text=mypurple] at ($(C21)+( 1.72,-0.60)$) {$1$};
\node[copylab,text=myorange] at ($(C21)+(-1.72,-0.60)$) {$2$};
\node[copylab,text=mypink]   at ($(C21)+( 0.00, 1.85)$) {$3$};

% (2,2)
\node[copylab,text=mypurple] at ($(C22)+( 1.72,-0.60)$) {$1$};
\node[copylab,text=myorange] at ($(C22)+(-1.72,-0.60)$) {$2$};
\node[copylab,text=mypink]   at ($(C22)+( 0.00, 1.85)$) {$3$};

% ---------------------------------------------------------
% Special blue edges
% ---------------------------------------------------------
% In K5 labeled 1 inside (1,1): edges 02 and 24 blue
\BlueEdge{P11}{0}{2}
\BlueEdge{P11}{2}{4}

% In K5 labeled 2 inside (1,2): edge 13 blue
\BlueEdge{O12}{1}{3}

% In K5 labeled 2 inside (2,2): edge 13 blue
\BlueEdge{O22}{1}{3}

% In K5 labeled 3 inside (2,1): edge 24 blue
\BlueEdge{T21}{2}{4}

% ---------------------------------------------------------
% Dotted matchings
% ---------------------------------------------------------
\begin{scope}[on background layer]

% 1) From K5 1 in (1,1) to K5 2 in (1,2): i -> i+1 mod 5
\foreach \i/\lane in {
    0/1.95,
    1/2.15,
    2/2.35,
    3/2.55,
    4/2.75
}{
    \pgfmathtruncatemacro{\j}{mod(\i+1,5)}
    \draw[match]
        (P11-v\i)
        .. controls ($(P11-v\i)+(1.00,\lane)$)
                 and ($(O12-v\j)+(-1.00,\lane)$)
        .. (O12-v\j);
}

% 2) From K5 2 in (1,2) to K5 2 in (2,2): i -> i
\foreach \i/\lane in {
    0/4.55,
    1/4.75,
    2/4.95,
    3/5.15,
    4/5.35
}{
    \draw[match]
        (O12-v\i)
        .. controls (\lane,1.25) and (\lane,5.75)
        .. (O22-v\i);
}

% 3) From K5 2 in (2,2) to K5 3 in (2,1): i -> i+1 mod 5
\foreach \i/\lane in {
    0/4.95,
    1/5.20,
    2/5.45,
    3/5.70,
    4/5.95
}{
    \pgfmathtruncatemacro{\j}{mod(\i+1,5)}
    \draw[match]
        (O22-v\i)
        .. controls ($(O22-v\i)+(-1.10,-\lane+4.15)$)
                 and ($(T21-v\j)+( 1.10,-\lane+4.15)$)
        .. (T21-v\j);
}

% 4) Between K5 3 in (2,1) and K5 1 in (1,1): i -> i
\foreach \i/\lane in {
    0/2.05,
    1/2.25,
    2/2.45,
    3/2.65,
    4/2.85
}{
    \draw[match]
        (T21-v\i)
        .. controls (\lane,5.85) and (\lane,1.15)
        .. (P11-v\i);
}

\end{scope}

\end{tikzpicture}%
}
    \caption{ Illustration of the translation invariance of $\tau$ restricted to a copy of $K_5$. The diagram traces some edges of the same color from the edge $02$, along a cycle, and back to the edge $24$.}
    \label{fig:TransInvariant}
\end{figure}
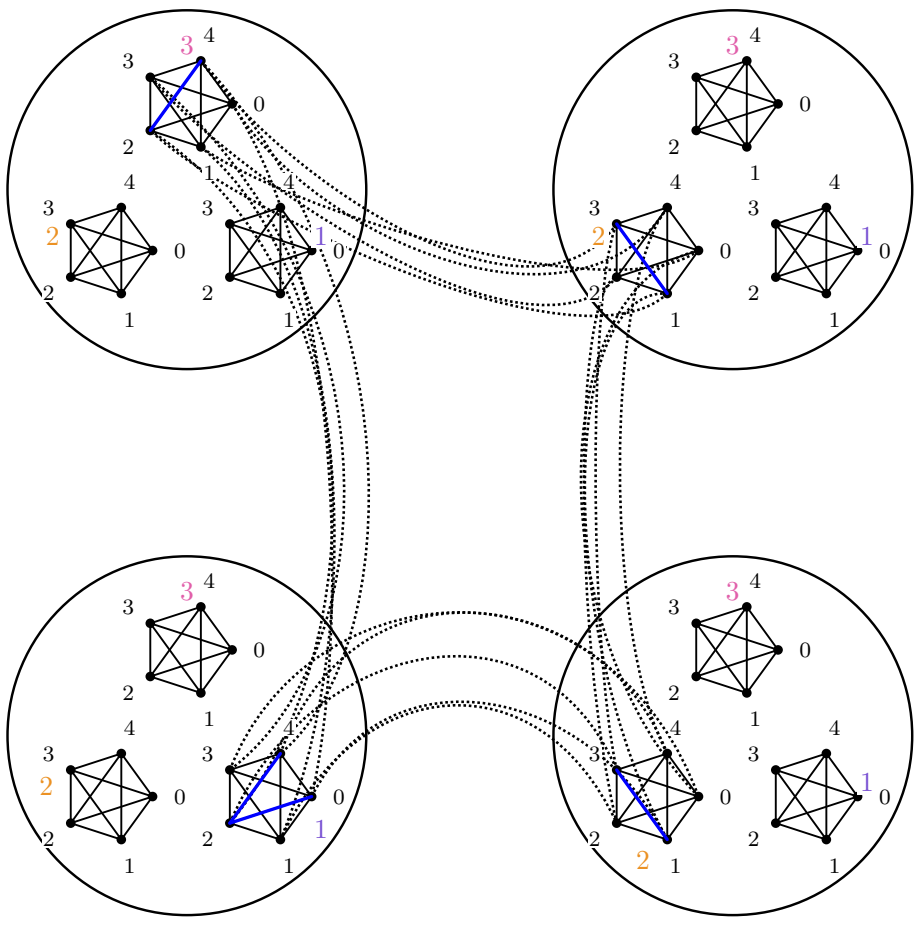

\begin{lemma}\label{lem: pentagonalcoloring}
    Let $n_1,n_2>1$ be integers and suppose $\tau$ is a Ramsey coloring of $G'_{n_1\times n_2}$ with respect to $\mathcal{T}$, then either $\tau \equiv \tilde{\chi}_\pentagon$, or $\tau$ is obtained from $\tilde{\chi}_\pentagon$ via a color swap.
\end{lemma}
\begin{proof}
    By Lemma \ref{lem: UniqueExtensions}, it is enough to prove that the clique $W:=(1,1,1,-)$ in $G'_{n_1 \times n_2}$ is colored according to $\chi_\pentagon$ up to a color swap. Fix an edge $(1,1,1,k_1)(1,1,1,k_2)$ and notice that by the proof of Lemma \ref{lem: UniqueExtensions} (or by looking at Figure \ref{fig:TransInvariant})
    \begin{align*}
         \tau\Bigl((1,1,1,k_1)(1,1,1,k_2) \Bigr)&= \tau\Bigl((1,2,2,k_1+1)(1,2,2,k_2+1) \Bigr) \\
         =\tau\Bigl((2,2,2,k_1+1)(2,2,2,k_2+1) \Bigr)
         &= \tau\Bigr( (2,1,3,k_1+2)(2,1,3,k_2+2)\Bigl)\\
         =\tau\Bigl((1,1,1,k_1+2)(1,1,1,k_2+2) \Bigr).
    \end{align*} 
 Therefore the coloring $\tau|_W$ is invariant under translation by $2$, which implies that $\tau|_W$ is invariant under every translation. By Fact \ref{fct: PentagonUnique}, both the blue and the red color classes of $\tau|_W$ are copies of $C_5$. The only copies of $C_5$ on $\mathbb{Z}_5$ invariant under translation are $012340$ and $024130$, and thus $\tau$ is either $\chi_{\pentagon}$  on $W$ or is obtained from it by a color swap.
\end{proof}

While $G'_{n_1\times n_2}$ is not necessarily $\mathcal{T}$\textit{-Ramsey} co-critical, we prove that $G'_{n_1 \times n_2}+\bar{e} \rightarrow \mathcal{T}$ for every diagonal non-edge $\bar{e}$. When $n_1,n_2$ are large, diagonal non-edges are almost all non-edges in  $G'_{n_1\times n_2}$.

\begin{lemma}\label{lem: diagonalnonedges}
    Let $\bar{e} = (a_1,b_1,i_1,j_1)(a_2,b_2,i_2,j_2)$ be a non-edge in $G'_{n_1 \times n_2}$ such that $a_1 \neq a_2$ and $b_1 \neq b_2$, then $G'_{n_1 \times n_2} + \bar{e} \rightarrow \mathcal{T}$.
\end{lemma}
\begin{proof}
    Suppose towards a contradiction that there exists a $\mathcal{T}\textit{-Ramsey}$ coloring $\nu$ of $G'_{n_1 \times n_2}+ \bar{e}$. Taking $\tau$ to be the restriction of $\nu$ on the edges of $G'_{n_1 \times n_2}$ and applying Lemma \ref{lem: pentagonalcoloring}, we conclude that $\tau$ is $\tilde{\chi}_\pentagon$ up to a color swap. Without loss of generality, we may assume that $\tau$ is identical to $\tilde{\chi}_\pentagon$. Suppose $\nu$ extends $\tau$ by coloring $\bar{e}$ red (the other case is analogous). For every $i \in [3]$, we have
    \begin{itemize}
        \item $(a_1,b_1,i_1,j_1)$ is non-matched to $(a_1,b_2,i,j_1+i-i_1)$, and
        \item $(a_2,b_2,i_2,j_2)$ is non-matched to $(a_1,b_2,i,j_2)$.
    \end{itemize}
    By the pigeonhole principle there must exist some $i^* \in [3]$ such that $j_1+i^*-i_1-j_2 \neq \pm1$. Now, there must be an index $j^*$ such that $(a_1,b_2,i^*,j^*)$ is in the red common neighborhood of both $(a_1,b_2,i^*,j_1+i^*-i_1)$ and  $(a_1,b_2,i^*,j_2)$. This implies that $(a_1,b_1,i_1,j_1),(a_2,b_2,i_2,j_2),(a_1,b_2,i^*,j^*)$ is a red triangle under the coloring scheme $\nu$, a contradiction. 
\end{proof}

\begin{proof}(Upper bound of Theorem \ref{thm: triangles})
Let $n$ be a sufficiently large positive integer, we prove the existence of a $\mathcal{T}$\textit{-Ramsey} co-critical graph $G_n$ on $n$ vertices with maximum degree at most $\frac{24}{\sqrt{15}}\sqrt{n} +O(n^{1/4})$. First we use Proposition \ref{prop: squareapprox} with $C'=15$ to find positive integers $n_1$ and $n_2$ such that $n - O(n^{1/4})\leq 15n_1n_2\leq n$ and $15n_1,15n_2 \leq \sqrt{15n}+O(n^{1/4})$. $G'_{n_1\times n_2}$ then satisfies $v(G'_{n_1 \times n_2})= 15n_1n_2$, and $\Delta(G'_{n_1\times n_2}) \leq 12(n_1+n_2)\leq \frac{24}{\sqrt{15}}\sqrt{n}+O(n^{1/4})$. Lemma \ref{lem: RamseyColoringExistance} asserts $G'_{n_1 \times n_2}\not \rightarrow\mathcal{T}$. Since $v(G'_{n_1\times n_2})>5$, there must exist a supergraph $G_{n_1 \times n_2}\supset G'_{n_1 \times n_2}$ on the same vertex set such that $G_{n_1\times n_2}\coarrow \mathcal{T}$. By Lemma \ref{lem: diagonalnonedges}, all the edges in $S:=E(G_{n_1 \times n_2})-E(G'_{n_1\times n_2})$ are non-diagonal. Furthermore, every non-edge in a non-matching completes a $K_6$ in $G'_{n_1\times n_2}$. Therefore all edges in $S$ must lie completely within some subset of the type $(a,b,-,-)$. This implies that $\Delta(G_{n_1\times n_2})\leq \Delta(G'_{n_1 \times n_2})+15 \leq \frac{24}{\sqrt{15}}\sqrt{n}+O(n^{1/4})$. By Lemma \ref{lem:gaps}, there exists a $\mathcal{T}$\textit{-Ramsey} co-critical graph $G_n$ on $n$ vertices satisfying $\Delta(G_n) \leq \frac{24}{\sqrt{15}}\sqrt{n}+O(n^{1/4}).$\end{proof}

\begin{remark}
    The same proof strategy can be applied for the family $\mathcal{Q}=(K_4,K_4)$. The role of $K_5$ can be played by $K_{17}$, and the pentagonal coloring $\chi_\pentagon$ can be replaced by the translation invariant coloring of $E(K_{17})$ where each color class is a Paley graph. Following through with this approach gives $\Delta^*_{\mathcal{Q}}(n)\leq \frac{96}{\sqrt{17}}\sqrt{n}+O(n^{1/4}).$ So far we have been lucky that $K_{R(\mathcal{T})-1}$ and $K_{R(\mathcal{Q})-1}$ have highly symmetric (and unique) Ramsey colorings. It is unknown if such highly symmetric Ramsey colorings exist for other tuples of cliques. This is the main obstacle to overcome in Section \ref{sec: GeneralClique}. We also choose to write our product in a more general and abstract fashion as it could be of independent interest.
\end{remark}

\begin{remark}
    A weaker bound of $\Delta^*_\mathcal{T}(n) = O(\sqrt{n \log n})$ can be obtained by taking any triangle-saturated graph $G$ of max degree $\sqrt{t n}$, with the extra property that any two non-adjacent vertices have at least $t$ common neighbors, instead of the Rook graph above.
    By a probabilistic argument we can pick the matchings between every two copies of $K_5$'s corresponding to adjacent edges such that, for $t \approx \log n$, the resulting graph $H$ has a unique Ramsey coloring (up to color swaps), and the property that any two non-adjacent vertices have both a red path and a blue path of length $2$ between them, which implies $H \coarrow (K_3, K_3)$ with $\Delta(H) = \Theta(\sqrt{v(H) \log v(H)})$.
\end{remark}

\section{General Clique Tuple}\label{sec: GeneralClique}
We start this section by building a formal framework for our twisted graph product.

\subsection{A twisted graph product}

Recall that the loop completion $\Eloop{G}$ is obtained by adding all loops $(x, x)$ to the edge set of $G$, and  $\Earcs{G}$ is the set of all orientations of elements in $E^\circ(G)$. 

\begin{definition}
\label{def:graph_product}
    Given finite simple graphs $G$ and $H$ with no isolated vertices,  an \emph{$H$-twist of $G$} is any
    \(
        \lambda \colon \Earcs{G} \to \Aut(H),\: (x,y)\mapsto\lambda_{xy}
    \)
    satisfying
    \begin{equation} \label{eq:lambda-twisted}
        \lambda_{xy}=\lambda_{zy}\circ\lambda_{xz} \quad \text{for all } xy,xz,zy \in \Earcs{G}.
    \end{equation}
    The \emph{$\lambda$-twisted product of $G$ with $H$} is the  graph $\twistprod{G}{\lambda}{H}$ with
    \[
        \begin{aligned}
            V(\twistprod{G}{\lambda}{H}) &= V(G) \times V(H),\\
            E(\twistprod{G}{\lambda}{H}) &= \{(x,u)(y,v) \mid xy \in \Eloop{G}, \, v\lambda_{xy}(u) \in E(H)\}.
        \end{aligned}
    \]
\end{definition}

\begin{remark} \label{rmk:twist-observations}
    We are explicitly allowing for loops and repeated vertices and edges in the triangles and hence have
    \begin{equation} \label{eq:lambda-loops}
        \lambda_{xx} = \mathrm{id} \quad \text{for any } x \in V(G)
    \end{equation}
    as well as
    \begin{equation} \label{eq:lambda-anti-symmetric}
        \lambda_{xy} = \lambda_{yx}^{-1} \quad \text{for any } xy \in E(G).
    \end{equation}

    Let us check that $\twistprod{G}{\lambda}{H}$ is indeed well-defined as an undirected graph. To that end, we have
    \[v \lambda_{xy}(u) \in E(H) \iff \lambda_{yx}(v)\bigl(\lambda_{yx} \circ\lambda_{xy}(u)\bigr) \in E(H) \iff u \lambda_{yx}(v)\in E(H),\]
    where the first equivalence follows since $\lambda_{yx}$ is an automorphism and the second since $\lambda_{xy}=\lambda^{-1}_{yx}$. Furthermore, note that unlike the loop completion $\Eloop{G}$, the graph $\twistprod{G}{\lambda}{H}$ is loopless. When $\lambda_{xy} = \mathrm{id}$ for all $xy \in \Earcs{G}$ then this product is equal to the strong tensor product denoted by $G \underset{\bar{}}{\otimes} H$, as defined in \cite{GarmanRingeisenWhite1976}.
\end{remark}

\begin{figure}
	\centering
	\includegraphics[width=0.7\linewidth]{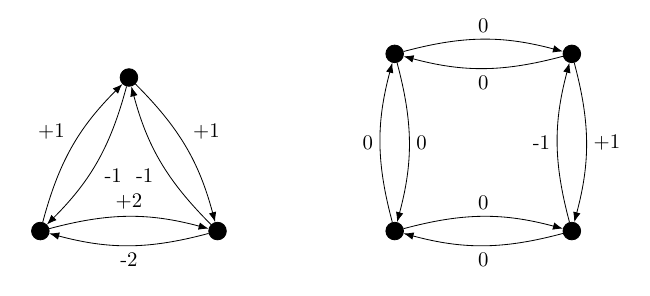}
	\caption{Two examples of $H$-twists depicted as labelled orientations of $G$, where $G=K_3$ in the left drawing and $G=C_4$ in the right drawing. In both cases $H$ is assumed to be a complete graph with vertex set $\Z_p$. An edge label $t$ stands for the automorphism $\Z_p\to\Z_p, a\mapsto a+t$. Here Condition \eqref{eq:lambda-twisted} means that edge labels along directed triangles sum to zero.} 
	\label{fig:twist}
\end{figure}

\begin{figure}
	\centering
	\includegraphics[width=0.3\linewidth]{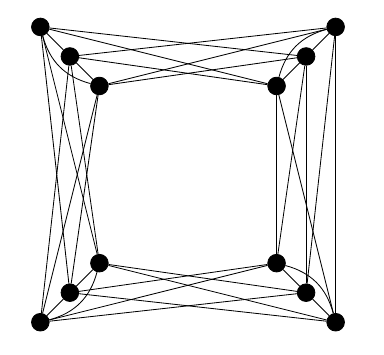}
	\caption{An $H$-twisted product with $H = K_3$ and $G = C_4$. The twist is taken from the example in Figure \ref{fig:twist}. Between the two copies of $K_3$ corresponding to an edge $xy\in E(G)$, we have a complete bipartite graph minus a perfect matching. The edges of that matching are of the form $v\lambda_{xy}(v)$ for $v\in V(H)$.}
	\label{fig:twisted_product}
\end{figure}

Two simple examples of twists are provided in Figure \ref{fig:twist} and an example of a twisted product is given in Figure \ref{fig:twisted_product}.

\begin{remark}
    Every $H$-twist of $G$ turns $\Earcs{G}$ into a voltage graph, which is the more general notion of labeling edges of a digraph using elements of some group that is often studied in topological graph theory \cite[Chapter 2]{Gross-Tucker_book}.
\end{remark}

Each vertex $x \in V(G)$ defines a copy of $H$ on $V^{x} \eqdef \{(x,u) \mid u \in V(H) \}$ in $\twistprod{G}{\lambda}{H}$, that is the projection of $\twistprod{G}{\lambda}{H}$ on $x$. If $xy \in E(G)$ and $B \eqdef V^x \cup V^y$, then $(\twistprod{G}{\lambda}{H})[B]$ is a $2$-blow up of $H$ where the automorphism $\lambda_{xy}$ determines which pairs of vertices are clones.

\begin{lemma} \label{lem:blowup-clique-injection}
    Given an $H$-twist $\lambda$ of $G$, vertex set $S$ in $\twistprod{G}{\lambda}{H}$, and vertex $z_0 \in V(G)$ satisfying
    \(
        x \in \Nloop{G}{z_0} \text{ for all } (x,u)\in S,
    \)
    the map
    \[
        f_{z_0} : S \to V(H), \: (x,u) \mapsto \lambda_{xz_0}(u)
    \]
    is a graph homomorphism $(\twistprod{G}{\lambda}{H})[S] \to H$.
\end{lemma}

\begin{proof}
We only need to prove that if $(x,u) \sim_{\twistprod{G}{\lambda}{H}}(y,v)$, then $f_{z_0}(x,u)\sim_{H}f_{z_0}(y,v)$. However, 
\begin{align*}
    (x,u) \sim_{\twistprod{G}{\lambda}{H}}(y,v) &\implies \lambda_{xy}(u) \sim_Hv \implies (z_0,\lambda_{yz_0}\circ \lambda_{xy}(u)) \sim_{\twistprod{G}{\lambda}{H}} (y,v)\\
     &\implies \lambda_{yz_0}\circ \lambda_{xy}(u) \sim_H \lambda_{yz_0}(v) \implies \lambda_{xz_0}(u)\sim_H \lambda_{yz_0}(v)\\
     &\implies f_{z_0}(x,u)\sim_H f_{z_0}(y,v).
\end{align*}
Where in the second implication we have used that $\lambda_{z_0y} = \lambda_{yz_0}^{-1}.$
\end{proof}

\begin{lemma} \label{lem:clique-number-degree}
    Given an $H$-twist $\lambda$ of $G$, we have
    \(
        \omega(\twistprod{G}{\lambda}{H}) = \omega(H)
        \mathand
        \Delta(\twistprod{G}{\lambda}{H})=\Delta(H)\bigl(\Delta(G)+1\bigr).
    \)
\end{lemma}

\begin{proof}
    First note that $H$ is a subgraph of $\twistprod{G}{\lambda}{H}$ and therefore $\omega(H) \leq \omega(\twistprod{G}{\lambda}{H})$. For the converse, suppose $S$ is a clique in $\twistprod{G}{\lambda}{H}$ then $x \in \Nloop{G}{z_0}$ for every $x,z_0$ in the projection of $S$ on the first coordinate. Fixing some $z_0$ as such and recalling \cref{lem:blowup-clique-injection}, we find a homomorphism $f_{z_0} \colon (\twistprod{G}{\lambda}{H})[S] \to H$. We are then done by noting that a graph homomorphism is always injective on cliques. For the maximum degree, note that for a given $x \in V(G)$ and $u \in V(H)$, any $y \in \Nloop{G}{x}$ contributes exactly $d_H (u)$ neighbors $\{ (y,v) \mid v \in V(H),\ v \sim_H \lambda_{xy}(u) \}$ in $\twistprod{G}{\lambda}{H}$ to $(x,u)$, that is
    \[
        d_{\twistprod{G}{\lambda}{H}}(x,u) = d_H(u) \, (d_G(x)+1),
    \]
    giving the claimed maximum degree.
\end{proof}

\subsection{Existence and properties of Ramsey colorings in twisted blowups}
Throughout the remainder of this section we shall fix some $(t_1,\dots,t_r)$, with integers $t_i \geq 3$, and recall that $\mathcal{K}=(K_{t_1},\dots,K_{t_r})$.
\begin{definition}\label{def: chilambda}
    Let $G,H$ be graphs with no isolated vertices, $\chi$ an $r$-coloring of $E(H)$, and $\lambda: \Earcs{G} \to \Aut_\chi(H)$ an $H$-twist, then we define
     \[
        \chi_\lambda: E(\twistprod{G}{\lambda}{H}) \to [r], \: (x,u)(y,v) \mapsto \chi \bigl(\lambda_{xy}(u),v\bigr).
    \]  
\end{definition}

 $\chi_\lambda$ is well-defined: $\lambda_{xy}(u) \sim_{H}v$ since $(x,u)\sim_{\twistprod{G}{\lambda}{H}}(y,v)$ and 
 \[
 \chi(\lambda_{xy}(u),v)=\chi\bigl(\lambda_{yx}\circ\lambda_{xy}(u), \lambda_{yx}(v)\bigr)=\chi(u,\lambda_{yx}(v)).
 \]
Where the first equality follows since $\lambda_{yx}\in \Aut_\chi(H)$.

 \begin{lemma}\label{lem:good-coloring-inheritence}
     Let $t_1,\dots,t_r\geq3$ be  integers, $G,H$ be graphs with no isolated vertices, $\chi$ an $r$-coloring of $E(H)$, and $\lambda: \Earcs{G} \to \Aut_\chi(H)$ an $H$-twist, if $\chi$ is a Ramsey coloring of $H$ with respect to $\mathcal{K}$ then $\chi_\lambda$ is a Ramsey coloring of $\twistprod{G}{\lambda}{H}$ with respect to $\mathcal{K}$.
 \end{lemma}
\begin{proof}
    Suppose for the sake of contradiction that $\chi_\lambda$ contains a monochromatic $K_{t_i}$ in color $i$ and let $S$ be the vertex set of said clique and $(z_0,w)=s\in S$ be an arbitrary vertex in it. By the proof of \cref{lem:clique-number-degree}, $f_{z_0}$ is an injection of $S$ into $(\twistprod{G}{\lambda}{H})[V^{z_0}]$. For $(x,u),(y,v) \in S$, we have
    \begin{align*}
        \chi_\lambda\bigl((x,u),(y,v)\bigr)&=\chi(\lambda_{xy}(u)v)= \chi_\lambda\bigl((z_0,\lambda_{yz_0}\circ\lambda_{xy}(u)), (y,v)\bigr) \\
        &=\chi(\lambda_{yz_0}\circ\lambda_{xy}(u), \lambda_{yz_0}(v))=\chi(\lambda_{xz_0}(u)\lambda_{yz_0}(v)) \\
        &=\chi_{\lambda}\bigl((z_0, \lambda_{xz_0}(u)), (z_0,\lambda_{yz_0}(v))\bigr).
    \end{align*}
Therefore, there is a(n injective) copy of $(\twistprod{G}{\lambda}{H})[S]$ inside $(\twistprod{G}{\lambda}{H})[V^{z_0}]$ under the coloring scheme $\chi_\lambda$ which is color isomorphic to $H$ under the coloring scheme $\chi$ (recall that $\lambda_{z_0z_0}=\mathrm{id}$). Since $\chi$ is a Ramsey coloring, we have a contradiction.
\end{proof}

\subsection{Controlling the Ramsey-behavior of a twisted blowup}
We continue with the set-up from the previous subsection and start with an important definition.

\begin{definition} \label{def:covering}
Suppose $x,y \in V(G)$ with $xy \notin \Eloop{G}$, we say that $(x,y)$ is \textit{covered by}  $\lambda$ if
\begin{equation} \label{eq:covering}
        \bigl\{\lambda_{zy} \circ \lambda_{xz}(u) \mid z \in \Nloop{G}{x} \cap \Nloop{G}{y}\bigr\} = V(H),
    \end{equation}
    for every $u \in V(H)$.
    For every vertex $x \in V(G)$ the covering degree of $x$ with respect to $\lambda$ is \[d_{\lambda}(x) \eqdef | \{y: xy\notin \Eloop{G} \mathand (x,y) \text{ is covered by $\lambda$}\}|.\]
    
    We say that an $H$-twist $\lambda$ of $G$ is \emph{$\ell$-covering} if for every $x \in V(G)$, we have $d_\lambda(x) \geq d_{\compl{G}}(x)-\ell$.
\end{definition}
In our treatment so far we have only required $H$ to have a Ramsey coloring with respect to $\mathcal{K}$. In the next definition, we introduce a new condition on $H$.
\begin{definition}\label{def: blowcritical}
    We say that a graph $H$ is \emph{blow-critical} if for every vertex $v \in H$, there exists a clique $C_v$ containing $v$ of size $\omega(H)$.
\end{definition}

\begin{lemma} \label{lem:almost-covering-clique-number-degree}
Suppose that $H$ is a blow-critical graph, $\lambda$ an $\ell$-covering $H$-twist of $G$. If $K$ is a supergraph of $\twistprod{G}{\lambda}{H}$ on the same vertex set with $\omega(K)=\omega(H)$, then
    \[
        \Delta(K) \le (v(H)-1)(\Delta(G)+1)+ \ell v(H).
    \]
\end{lemma}

\begin{proof}
    Assume there exists a vertex $x_u \eqdef (x,u) \in V(K)$ with $d_K(x_u) \ge (v(H)-1)(\Delta(G)+1) + \ell v(H) + 1$. Then there exist at least $d_{\compl{H}}(u)(\Delta(G)+1)+\ell v(H)+1$ edges in $E(K)-E(\twistprod{G}{\lambda}{H})$ incident to $x_u$. By pigeonhole there exists one new neighbor $y_v=(y, v) \in V(K)$ in $K$ such that either
    \begin{itemize}
        \item $xy \in \Eloop{G}$ and $\lambda_{xy}(u)=v$. Here $x\neq y$ since the newly added edge $x_uy_v$ is not a loop. We arrive at a contradiction by noting that the graph $K[V^x \cup \{y_v\}]$ contains a clique of size $\omega(H)+1$: Indeed, since $H$ is blow-critical, there is a clique of size $\omega(H)$ containing $x_u$ in $K[V^x]$, which after the addition of $x_uy_v$ is completely in the neighborhood of $y_v$.
        \item $xy \notin \Eloop{G}$ and $(x,y)$ is covered by $\lambda$. In this case there must exist some $z \in N_G(x)\cap N_G(y)$ such that $\lambda_{zy}\circ\lambda_{xz}(u)=v$. Let $w\eqdef\lambda_{xz}(u)=\lambda_{yz}(v)$ and $z_w\eqdef(z,w)$. Similarly to the above argument, $z_w$ is a member of some clique $C_{z_w}$ of size $\omega(H)$ in $K[V^z]$. If $C'_{z_w}=C_{z_w}-\{z_w\}$, then $C'_{z_w}\cup\{x_u,y_v\}$ is a clique of size $\omega(H)+1$ in $K$ giving us a contradiction.
    \end{itemize}
    
\end{proof}

\subsection{Special Graphs, Special Colorings}
\label{sec:vertex-transitive-graph}
In the triangle case of $\mathcal{K} = (K_3, K_3)$ we used graphs that had a unique Ramsey colorings. 
To gain more flexibility, we focus our attention to those graphs $H$ that are blow-critical, and that have a Ramsey coloring $\chi$ that is highly symmetric so as to allow $\lambda$ to be $\ell$-covering with $\ell$ sufficiently small. In this subsection we prove that such special graphs and colorings indeed exist.

\begin{lemma}\label{lem: SymmExist}
    Let $t_1,\dots,t_r \geq 3$ be positive integers and denote $m \eqdef R(t_1,\dots,t_r)-1$. There exists a graph $H$ and a coloring $\chi: E(H) \rightarrow [r]$ satisfying the following:
    \begin{enumerate}
    \item \label{itemedgeblow} $v(H)=4^{m-1}$, $\omega(H)=m$, and  $H$ is blow-critical, and
        \item \label{itemnonramsey}
$\chi$ is Ramsey with respect to $\mathcal{K}=(K_{t_1},\dots,K_{t_r})$, and
        \item \label{itemacttrans} There is a subgroup $\mathcal{Z}\subseteq \Aut_\chi(H)\subseteq \Aut(H)$ of size $v(H)$ which acts transitively on the vertices of $H$. We denote by $Z_{a-b}$ the automorphism in $\mathcal{Z}$ sending $b$ to $a$.
        
    \end{enumerate}
\end{lemma}
\begin{proof} We prove the above lemma via a construction and a few claims. First, let us define the graph $H$ as follows: \begin{itemize}
    \item  $V(H)=\{ v \in \Z^{m}_4: \sum_iv_i=0 \mod{4}\}$.
    \item  $E(H) \eqdef \{\{u,v\} \in \binom{V(H)}{2}:u-v=e_i-e_j \text{  for some distinct $i,j \in [m]$}\}$. Here $e_k$ is the vector consisting of $1$ in the $k^{th}$ coordinate and $0$ elsewhere.
\end{itemize}

We define a coloring scheme $\chi$ of $E(H)$ as in the lemma. First, let $c:E(K_m)\rightarrow[r]$ be a Ramsey coloring of $K_m$ with respect to $\mathcal{K}$ (here the vertex set of $K_m$ is $[m]$). Such a coloring is possible by the choice of $m$. For an edge $uv \in E(H)$ such that $u-v = e_i-e_j$ color $\chi(uv)=c(ij)$. $H$ is evidently a vertex transitive graph, as witnessed by the \emph{translation group} of $H$.
\begin{definition}
    For every $w \in V(H)$, we define the bijection $Z_w: V(H) \rightarrow V(H)$ sending $v$ to $v+w$. The translation group of $H$, denoted $\mathcal{Z}$,  is defined by $\mathcal{Z} \eqdef \{Z_w\}_{w\in V(H)}$ under the composition operation.
\end{definition}

The translation group $\mathcal{Z}$ acts transitively on the vertices of $H$. Furthermore, it is a subgroup of $\Aut_\chi(H)$. The next claim establishes \cref{itemacttrans}.
\begin{claim} \label{cl: ProveTrans}
    $\mathcal{Z}$ is a subgroup of $\Aut_\chi(H)$ and acts transitively on the vertices of $H$. 
\end{claim}
\begin{subproof}
    Given two vertices $u$ and $v$, the translation $Z_{v-u}$ sends $u$ to $v$. If $w \in V(H)$ is such that $u -w = e_i-e_j$, then for every $a \in V(H)$, $Z_a(u)-Z_a(w)= a+u -a - w=u-w=e_i-e_j$. This implies that $Z_a(u)Z_a(w) \in E(H)$ and that $\chi(Z_a(u)Z_a(w))=\chi(uw)$ establishing the claim.
\end{subproof}
Next, we shall need some information about the clique structure of $H$. Let us first introduce some notation. Given some $i\in [m]$, we let $L_{i,+} \eqdef \{0\} \cup \{e_i-e_j\}_{j\neq i}$ and $L_{i,-}=\{0\}\cup\{-e_i+e_j \}_{j\neq i}$. Note that given any vertex $v \in V(H)$ and any $i \in [m]$, the sets $v+L_{i,+}$ and $v+L_{i,-}$ are both cliques in $H$ of size $m$ containing $v$. The next claim asserts that all large cliques in $H$ lie inside one of those star-like cliques and thereby establishing Item \ref{itemedgeblow}.

\begin{claim}\label{cl: starclique}
    If $C \subseteq V(H)$ is a clique in $H$, then there exists some $i \in [m]$ and $v \in V(H)$ such that either $C \subseteq v + L_{i,-}$ or $C \subseteq v+L_{i,+}$.
\end{claim}
\begin{subproof}
    We may assume that $C$ has order at least $3$. Fix some arbitrary vertex $v \in C$ and for every $u \in C-\{v\}$, write $v-u = e_{i_u}-e_{j_u}$. Since $C$ is a clique, for any distinct $w,u \in C-\{ v\}$, we must have $w-u = e_{i'}-e_{j'}$ for some distinct $i',j' \in [m]$. However,
    \begin{equation}\label{eq: z4}e_{i'}-e_{j'}=w-u= v-u - (v-w)=e_{i_u}-e_{j_u}-(e_{i_w}-e_{j_w}).
    \end{equation}
    This implies that either \begin{itemize}
        \item $i_u=i_w$ and $j_u \neq j_w$, in which case we might take $i=i_u=i_w$ and $C \subseteq v+L_{i,-}$. Indeed, if $x \in C-\{v,u,w\}$ and $i_x \neq i_u$, then by similar arithmetic to Equation~\eqref{eq: z4}, we have $x-u =e_{i_u}-e_{i_x} +(e_{j_x}-e_{j_u})$. Since $ux$ is an edge in $H$ this implies that $j_u=j_x$. The same treatment yields that $j_w=j_x$ which is contradictory since $j_u\neq j_w$.
        \item $j_u=j_w$ and $i_u \neq i_w$, in which case we might take $j=j_u=j_w$ and $C \subseteq v+L_{j,+}$. Indeed, if $x \in C-\{v,u,w\}$ and $j_x \neq j_u$, then by similar arithmetic to Equation~\eqref{eq: z4}, we have $x-u =e_{i_u}-e_{i_x} +(e_{j_x}-e_{j_u})$. Since $ux$ is an edge in $H$ this implies that $i_u=i_x$. The same treatment yields that $i_w=i_x$ which is contradictory since $i_u\neq i_w$.
    \end{itemize} 
\end{subproof}
In the next claim, we establish \cref{itemnonramsey}. First, for two graphs $F_1,F_2$ and coloring schemes $\phi_1,\phi_2$ of the edges of $F_1,F_2$, respectively, a coloring isomorphism $\psi:(F_1,\phi_1)\rightarrow(F_2,\phi_2)$ is a graph isomorphism between $F_1$ and $F_2$ that preserves the color of each edge.
\begin{claim}\label{cl: ChiIsNonRamsey}
   $\chi$ is a Ramsey coloring of $H$ with respect to $\mathcal{K}$.
\end{claim}
\begin{subproof}
    Recall that $c$ is a Ramsey coloring of $K_m$ with respect to $\mathcal{K}$. It is enough then to establish that for every clique $C\subseteq V(H)$, there exists a coloring isomorphism $\psi:(H[C],\chi|_C)\rightarrow (K_m[S],c|_S)$ where $S$  is some subset of $V(K_m)$. By \cref{cl: starclique}, $C$ must be a subset of $v + L_{i,+}$ or $v + L_{i,-}$ for some $i \in [m]$ and $v\in V(H)$. For either sign, $\psi(v\pm(e_i-e_j))=j$ for $j\in[m]$ defines a coloring isomorphism from $v+L_{i,\pm}$ to $K_m$ under $c$. Restricting the isomorphism to $C$ implies the claim.
\end{subproof}
 
\end{proof}

\subsection{Proof of Theorem \ref{thm: GeneralCliques}}

As we remarked earlier, the lower bound in Theorem \ref{thm: GeneralCliques} follows from Inequality~\eqref{eq: rholowerbound}. For the upper bound, fix some $t_1,\dots,t_r \geq 3$ and let $\mathcal{K}=(K_{t_1},\dots,K_{t_r})$. Let $H$ be the graph guaranteed by Lemma \ref{lem: SymmExist} and $\chi$ its symmetric coloring. Let $n$ be a sufficiently large integer and $n_1,n_2$ as in Proposition \ref{prop: squareapprox} with $C'=v(H)^2$. Let $G=A^{v(H)}_{n_1\times n_2}$ be the $v(H)$\textit{-blowup} of the rook graph $R_{n_1\times n_2}$. For $(x,y)\in\Earcs{G}$ with $x=(a_1,b_1,u_1)$ and $y=(a_2,b_2,u_2)$, where $u_1,u_2\in V(H)$, set
\begin{itemize}
    \item $\lambda_{xy}=\mathrm{id}$ if $b_1=b_2$, including loops,
    \item $\lambda_{xy}=Z_{u_2-u_1}$ if $a_1=a_2$ and $b_1\neq b_2$.
\end{itemize}
The shifts telescope along each row, so \eqref{eq:lambda-twisted} holds.
We make the following observations about the graph $\twistprod{G}{\lambda}{H}$:
\begin{itemize}
    \item $v(\twistprod{G}{\lambda}{H})= v(H)^2 n_1n_2 \geq n-O(n^{1/4})$ and $\Delta(\twistprod{G}{\lambda}{H})\leq v(H)^2(n_1+n_2)=O(\sqrt{n})$.
    \item By Lemma \ref{lem:good-coloring-inheritence}, $\chi_\lambda$ is a Ramsey coloring of $\twistprod{G}{\lambda}{H}$ with respect to $\mathcal{K}$.
    \item Set $\ell = v(H)\,(n_1+n_2)$, then $\twistprod{G}{\lambda}{H}$ is $\ell$\textit{-covered}: Let $x=(a_1,b_1,u_1)$ and $y=(a_2,b_2,u_2)$ such that $a_1\neq a_2$ and $b_1\neq b_2$. For $v \in V(H)$, let $z_v=(a_1,b_2,v)$ then for every $u \in V(H)$ we have $\lambda_{z_vy}\circ\lambda_{xz_v}(u)= \text{id} \circ Z_{v-u_1}(u)=u+v-u_1$, therefore $\{\lambda_{z_vy}\circ \lambda_{xz_v}(u)\}_{v\in V(H)}$ spans all of $V(H)$. This treatment covers all but at most $v(H)^2(n_1+n_2)$ vertices.
\end{itemize}
Lastly, we take a supergraph $K$ of $\twistprod{G}{\lambda}{H}$ on the same vertex set such that $K \coarrow \mathcal{K}$. Since $K\not \rightarrow \mathcal{K}$, we have $\omega(H)\leq \omega(K) \leq m=R(\mathcal{K})-1=\omega(H) $. By Lemma \ref{lem:almost-covering-clique-number-degree}, \[\Delta(K) \leq v(H)\bigl(\Delta(G)+1\bigr)+\ell v(H) \leq v(H)^2 (n_1+n_2+1)+v(H)^2(n_1+n_2)\leq O(\sqrt{n}). \]
Lastly we apply Lemma \ref{lem:gaps} to conclude that there exists a graph on $n$ vertices, Ramsey co-critical with respect to $\mathcal{K}$, and has maximum degree at most $O(\sqrt{n})$.

\section{Co-criticality of Quadrilaterals}\label{sec: Quadrilaterals}

Before we divert our attention to graphs other than cliques, we might dissect our earlier proof. The proof used a fixed-size gadget $H \notarrows(K_{t_1},\dots,K_{t_r})$ and then blew up this gadget in a careful way so as to keep the maximum degree as low as possible. The validity of the blow-up part of the proof depended heavily on our target graphs being cliques. One might expect immediate challenges when the target graph contains a non-edge, or even worse: when the graph is bipartite. Motivated by the necessity of new methods, we study the co-criticality of $C_4$ in this section.  We shall use some classical theorems from Turán theory.
\begin{theorem}[Füredi \cite{1994:Furedi:quadrilateral-free,1996:Furedi:NumEdQuaFree}]\label{thm: Furedi} Let $G$ be a $C_4$-free graph on $q^2+q+1$ vertices for some $q \geq 25$, then $e(G) \leq \frac{q(q+1)^2}{2}$. Furthermore, the equality holds only for polarity graphs of projective planes.
\end{theorem}
The next ingredient is a simple proposition about polarity graphs.
\begin{proposition}\label{prop: Cherries}
    Let $P$ be a projective plane with $q^2+q+1$ points and $\pi$ be a polarity of $P$. Let $G_\pi$ be the resulting polarity graph, then $\diam(G_\pi)=2$.
\end{proposition}
\begin{proof}
    Let $x,y$ be points of $P$ such that $xy \notin E(G_\pi)$. Since $\pi(x)$ and $\pi(y)$ are two distinct projective lines, they must intersect in a point $z$. Note that $z$ is distinct from $x$ and $y$ since $xy$ is a non-edge, and therefore there exists a path of length two with endpoints $x$ and $y$.
\end{proof}

The next ingredient is one way to arrive at some polarity graphs. We start with a definition.
\begin{definition}[Planar Difference Sets] Let $N$ be a positive integer. A planar difference set of the group $\Z_N$ is a subset $D \subseteq \Z_N$ such that $\forall x \in \Z_N \setminus \{0\}$, there exists a unique ordered pair of distinct elements of $D$, say  $(d_1,d_2) $, such that $x=d_1-d_2 \:\:\:\:\mod( N)$.

\end{definition}
Note that when a planar difference set $D$ of $\Z_N$ exists, then necessarily $N= (|D|-1)^2+|D|$. 
It is called planar since it gives rise to a finite projective plane by taking the translates of $D$ by elements of $\Z_N$ as the lines and the elements of $\Z_N$ as the points. 
One can also construct a graph $G_D$ based on the difference set $D$ as follows (here we omit $N$ as to be determined completely by $D$): The vertex set of $G_D$ is simply $\Z_N$, while a pair of distinct vertices $i,j \in \Z_N$ are adjacent if and only if $i+j \in D  \mod(N)$. There are two important properties of such a graph $G_D$:
\begin{itemize}
    \item $G_D$ contains no $C_4$. Indeed, suppose that such a cycle exists, say with vertex set $x_1,x_2$ completely joined to $y_1,y_2$, then there exist some $d_{11},d_{12},d_{21},d_{22} \in D$ such that modulo $N$
    \begin{align}
    x_1+y_1&=d_{11} \\
    x_1+y_2&=d_{12} \\
    x_2+y_1&=d_{21} \\
    x_2 + y_2&=d_{22}
    \end{align}
    However this entails that $d_{11}-d_{12}=d_{21}-d_{22}=y_1-y_2\neq 0$. By the uniqueness property of the planar difference set $D$, we conclude that $d_{11}=d_{21}$ and $d_{12}=d_{22}$. This immediately gives that $x_1=x_2$, providing us a contradiction.
    
        \item If $N$ is odd then $e(G_D)= \frac{|D|N}{2}-\frac{|D|}{2}$. Indeed, every vertex is of degree $|D|$ except for vertices $x$ satisfying $2x\in D$. Finally, the map $x \to 2x$ is a bijection in $\Z_N$ for odd values of $N$.
\end{itemize}

\begin{remark}
Notice that if a planar difference set $D$ of size $q+1$ exists in $\Z_{q^2+q+1}$, then the resulting graph $G_D$ has $e(G_D)=\frac{1}{2}(q+1)(q^2+q+1)-\frac{q+1}{2}=\frac{1}{2}q(q+1)^2$ edges. \cref{thm: Furedi} then tells us that for large enough odd prime power $q$, $G_D$ is extremal and must be a polarity graph of a projective plane. This is also easy to see directly but is omitted for conciseness.
The next ingredient is the following result of Jungnickel about finding disjoint planar difference sets, which will give us edge-disjoint copies of extremal $C_4$-free graphs on the same vertex set.

\end{remark}
\begin{theorem}[Jungnickel \cite{1991:Jungnickel:DisjDiffSet}]\label{thm: JungNickel}
  There exist two disjoint planar difference sets of order $q+1$ in $\Z_{q^2+q+1}$ for any prime power $q$.  
\end{theorem}

    Let $q$ be a prime power and $D_1,D_2$ be two disjoint planar difference sets in $\Z_{q^2+q+1}$, then $G_{D_1}$ and $G_{D_2}$ share the same vertex set and are edge disjoint. Lastly, we need the following number theoretic ingredient.
\begin{theorem}[Ingham \cite{primecubes}] \label{thm: primecubes}For every sufficiently large integer $k$, there exists a prime $p$ such that $k^3 < p < (k+1)^3$.
\end{theorem}
\begin{corollary}\label{cor: primesum}
    Let $f: \mathbb{R}_+\rightarrow \mathbb{R}_+$ be defined by $f(x)=x^3+x^2+x$. Every sufficiently large positive integer $n$ can be written as
    \[ \sum^{10}_{i=1}f(p_i)+g_n, \]
    where each $p_i$ is a prime at least $25$ and $0\leq g_n=o(n^{1/3})$.
\end{corollary}
\begin{proof}
    For a sufficiently large integer $s$, let $k=\lfloor s^{1/9}\rfloor-1$, by Theorem \ref{thm: primecubes}, there exists a prime $p$ such that $k^3 < p < (k+1)^3$. However, this entails that 
    \[k^9 < p^3 < f(p) <(p+1)^3 \leq  (k+1)^9\leq s.\]
    Therefore, 
    \[2p^2+2p+1=(p+1)^3-f(p)\leq s-f(p)\leq s-k^9=O(s^{8/9}).\]
    Thus both $p$ and the remainder tend to infinity with $s$. Iterating ten times starting with $s=n$, we get
    \[n=\sum^{10}_{i=1} f(p_i)+ O(n^{(\frac{8}{9})^{10}})=\sum^{10}_{i=1}f(p_i) +o(n^{1/3}).\]
\end{proof}

\begin{theorem}
  Set $\mathcal{C}=(C_4,C_4)$ then  $\Delta^*_{\mathcal{C}}(n) \leq O(n^{1/3})$ for large enough $n$.
\end{theorem}
\begin{proof}

First use Corollary \ref{cor: primesum} to write $n=\sum^{10}_{i=1}f(p_i) + g_n$ where $g_n =o(n^{1/3})$. For each $i \in [10]$, let $D^i_1$ and $D^i_2$ be two disjoint planar difference sets of size $p_i+1$ guaranteed by \cref{thm: JungNickel}. Let $\Gamma_i$ be the union of the two graphs $G_{D^i_1}$ and $G_{D^i_2}$ (on the same vertex set.)  Let $\Lambda_i$ be the graph consisting of the vertex disjoint union of $p_i$ copies of $\Gamma_i$. Finally, let $\Sigma$ be the vertex disjoint union of all $\Lambda_i$ alongside $g_n$ isolated points.  Since each copy of $\Gamma_i$ is colorable in red and blue without a monochromatic $C_4$ (make the two color classes $G_{D^i_1}$ and $G_{D^i_2}$), and $C_4$ is a connected graph, we conclude that $\Sigma \notarrows (C_4,C_4)$. Let $\tilde{\Sigma}$ be a co-critical completion of $\Sigma$. We claim that $\Delta(\tilde{\Sigma})\leq \Delta(\Sigma) + 7\sum^{10}_{i=1}p_i+n^{1/3}=:\delta$. Assume otherwise, that is, there is some $v \in V(\tilde{\Sigma})$ such that $d_{\tilde{\Sigma}}(v) \geq \delta+1$ then $d_{\tilde{\Sigma}}(v)-d_{\Sigma}(v)\geq 7\sum_i p_i+n^{1/3}$, then there exists some $i \in [10]$ and one copy of $\Gamma_i$ where $v$ has at least $7$ new neighbors. Fix one such copy of $\Gamma_i$, say $\Gamma^0_i$. Suppose now that there exists a $2$-coloring of $\tilde{\Sigma}$ without a monochromatic $C_4$. Since each copy of $\Gamma^{0}_i$ is on $p_i^2+p_i+1$ vertices and $e(\Gamma_i)=2\ex(p_i^2+p_i+1,C_4)$ edges, \cref{thm: Furedi} implies that each induced color class on $\Gamma^0_i$ must be a polarity graph of a projective plane. This immediately means that $v \notin V(\Gamma^0_i)$. Suppose without loss of generality that at least $4$ out of the at least $7$ added edges with one endpoint being $v$ and the other in $V(\Gamma^0_i)$ are colored red and let $x_1,x_2,x_3,x_4$ be the endpoints of these edges in $V(\Gamma^0_i)$. Note that the red graph induced on $\{x_1,x_2,x_3,x_4\}$ contains no $C_4$ and therefore, without loss of generality $x_1x_2$ is not an edge in the red graph induced on $V(\Gamma^0_i)$. By the remark above, the red graph induced on $V(\Gamma^0_i)$ is a polarity graph of a projective plane. By \cref{prop: Cherries}, there exists some $y \in V(\Gamma^0_i)$ such that $x_1yx_2$ is a red path of length two. However, this means that $vx_1yx_2v$ is a red $C_4$ contradictory to the edge coloring containing no monochromatic $C_4$. Thus $\Delta(\tilde{\Sigma}) \leq \Delta(\Sigma)+7 \sum^{10}_{i=1}p_i +g_n\leq O(n^{1/3})$.
\end{proof}

\section{General Sublinear Upper Bound}\label{sec: GeneralSublinear}

In this section we provide a somewhat more general upper bound to our parameter. To that end, we recall some definitions and preliminaries.
\begin{definition}
  We define the \emph{$2$-density}, denoted $m_2(H)$, of a graph $H$ to be $0$ if $e(H) =0$, $1/2$ if $e(H)=1$, and
  \[m_2(H)= \underset{J \subseteq H: v(J)\geq 3}{\max} \frac{e(J)-1}{v(J)-2}.\]
\end{definition}
A well-known theorem of Rödl and Ruciński \cite{1993:RodlRucinski,1995:RodlRucinski} establishes the probability threshold for the random graph to arrow a fixed graph $H$.
\begin{theorem}[Rödl-Ruciński \cite{1993:RodlRucinski, 1995:RodlRucinski}]\label{thm: rodlrucinski}
    Let $H$ be a graph which is not a forest and sample $G \sim G(n,p)$. There exist constants $C' \eqdef C'(H)>c \eqdef c(H)>0$ such that 
   
    \begin{equation}
  \underset{n\rightarrow \infty} {\lim} \mathbb{P} \bigl(G \arrows (H,H) \bigr)  =
    \begin{cases}
      1 & p \geq C' n^{-1/m_2(H)} \\
      0 &  p \leq c n^{-1/m_2(H)}
    \end{cases} 
    .
\end{equation}
\end{theorem}
The asymmetric analogue of the above theorem has also been established: The $1$-statement was proved by Mousset, Nenadov, and Samotij \cite{2020:Mousset:Towards} and the $0$-statement established by Christoph, Martinsson, Steiner, and Wigderson \cite{2025:Christoph:Resolution}. For the simplicity of presentation we will require a weakening of the $1$-statement of the asymmetric analogue due to  Gugelmann, Nenadov, Person, {\v{S}}kori{\'c}, Steger, and Thomas \cite{2017:Gugelmann:Symmetric}. To introduce the theorem, we first need a definition. 
\begin{definition}
    For two graphs $H_1$ and $H_2$ with $m_2(H_1) \geq m_2(H_2) \geq 1$, the \emph{mixed $2$-density} is defined as follows: 
    
    \[m_2(H_1,H_2) \eqdef \underset{J \subseteq H_1: v(J)\geq2}{\max} \:\:\:\:\frac{e(J)}{v(J)-2+1/m_2(H_2)}.\]
\end{definition}
The following bound is distilled directly from the proof of Theorem 38 in \cite{2020:Mousset:Towards}.

\begin{theorem}[Gugelmann et al.~\cite{2017:Gugelmann:Symmetric} Theorem 38]\label{thm: Mousset}
    Let $H_1,H_2$ be two graphs satisfying $m_2(H_1) \geq m_2(H_2)>0$. For every $L>0$, there exists a constant $C=C(L,H_2,H_2)>0$ such that for $p \geq Cn^{-1/m_2(H_1,H_2)}\log n$, we have for $G \sim G(n,p)$  
    \begin{equation}
        \mathbb{P} \bigl(G \notarrows (H_1,H_2) \bigr)  \leq e^{-L n^{2-1/m_2(H_2)}\log n}.
    \end{equation}
\end{theorem}

\begin{definition}\label{def:nicegraphs}[Nice Graphs]
 We call a graph $H$ nice if  there is some vertex $v \in H$ such that the subgraph $H'=H-v$ satisfies $1\leq m_2(H')\leq m_2(H,H') <m_2(H)$.
\end{definition}

  Among the examples of nice graphs we have complete graphs $K_t$ for $t \geq 4$, complete bipartite graphs $K_{t,t}$ with $t \geq 3$, and cycles longer than the triangle. Asymptotically almost all graphs are nice. Lastly, we will need the following standard concentration inequality of Chernoff.

\begin{theorem}
Suppose $X_1, ..., X_n$ are independent random variables taking values in $\{0, 1\}$. Let $X$ denote their sum and let $\mu \eqdef E[X]$ denote the sum's expected value. Then for any $\delta >0$
\[\mathbb{P}(X\geq (1+\delta)\mu) \leq \exp \biggl(-\frac{\delta^2 \mu }{2+\delta}\biggr)\]
\end{theorem}
We are now ready to state our general sublinear upper bound.
\begin{theorem}\label{thm: GeneralUpperBound}
Let $H$ be a nice graph with $v$ as a witness vertex, that is, $m_2(H)>m_2(H,H-v)\geq m_2(H-v)\geq1$. Set $H'=H-v$, and $\alpha \eqdef 1-\frac{m_2(H,H')}{m_2(H)}$, then
\begin{equation}
    \Delta^*_{(H,H)}(n) \leq O(n^{1-1/m_2(H)}+ n^{(1-\alpha)+o(1)}).
\end{equation}
\end{theorem}
\begin{proof}
    Fix some $H$ as in the statement of the theorem. Let $\varepsilon >0$ be an arbitrarily small real number and let $c$ be as in the $0$-statement of \cref{thm: rodlrucinski}. For a natural number $n$, choose $p = cn^{-1/m_2(H)}$ and pick some $G \sim G(n,p)$. \cref{thm: rodlrucinski} then implies that with high probability $G \notarrows (H,H)$. Set $m \eqdef n^{1-\alpha+\varepsilon}$. Notice that for any vertex subset $X \subseteq V(G)$ of size $|X|=m$, $G[X] \sim G(m,cn^{-1/m_2(H)})=G(m,cm^{-\frac{1}{m_2(H)(1-\alpha+\varepsilon)}})$. Notice that
    \begin{equation}
        m^{-\frac{1}{m_2(H)(1-\alpha+\varepsilon)}}\gg m^{-1/m_2(H,H')}\log n,
    \end{equation}
    by definition of the parameter $\alpha$. This entails that for some fixed $X \in \binom{V(G)}{m}$, and any $L >0$, for $n$ sufficiently large, we have
    \begin{equation}
        \mathbb{P}\Bigl( G[X] \notarrows (H,H')\Bigr) \leq e^{-L m^{2-1/m_2(H')}\log m} \leq e^{-L'm\log n}, 
    \end{equation}
     where we used that $m_2(H')\geq 1$. Note that here we can take $L'$ as large as we would like, by taking $L$ sufficiently large, which could be done by taking $n$ sufficiently large. Taking a union bound over all $m$-subsets $X\subseteq V(G)$, we have
    \begin{align}
        \mathbb{P}\Biggl( \exists X \in \binom{V(G)}{m}: G[X] \notarrows (H,H')\Biggr) &\leq \binom{n}{m}e^{-n \log n} = \binom{n}{n^{1-\alpha+\varepsilon}}e^{-L'm\log n}\\
        &\leq (n^{\alpha-\varepsilon }e)^{n^{1-\alpha+\varepsilon}}e^{-L'm\log n} \overset{n\rightarrow \infty}{\rightarrow}0,
    \end{align}
    where we recall that $\varepsilon$ was taken arbitrarily small. Lastly, it is easy to see by Chernoff and a union bound that with high probability $\Delta(G) \leq 2 pn= 2cn^{1-1/m_2(H)}$. We can then fix some $G \sim G(n,p)$ satisfying the following:
    \begin{enumerate}
        \item $G \notarrows (H,H)$.
        \item For every $X \in \binom{V(G)}{m}$, $G[X] \arrows (H,H')$.
        \item $\Delta(G) \leq 2cn^{1-1/m_2(H)}$.
    \end{enumerate}
Now we keep adding edges arbitrarily to $G$ until it is co-critical for $H$ (choosing added edges arbitrarily when a choice is necessary.) This process certainly terminates. We claim that by the end of the process, for any vertex $v \in V(G)$, at most $2m$ new edges were added incident to $v$. To see this, suppose more than $2m$ edges were added incident to one vertex $v$. Let $G'$ be the graph immediately after the process added the $2m$th edge incident to $v$. Certainly, $G'\notarrows (H,H)$. However, suppose $\chi$ is a coloring of $G'$ with no monochromatic copy of $H$. Let $X'$ be the $2m$ vertices adjacent to $v$ in $G'$ but not in $G$. WLOG, by the pigeonhole principle, there is some $X \subseteq X'$ with $|X|\geq m$ such that the edges between $v$ and $X$ are all colored blue. However, $G[X] \arrows (H,H')$ which means that inside $G[X]$ either there is a red copy of $H$ or a blue copy of $H'$. After potentially appending $v$ to a blue copy of $H'$ to obtain a blue copy of $H$, we see that $G'$ contains a monochromatic copy of $H$.
\end{proof}

\cref{thm: GeneralUpperBound} does not give a sublinear bound to every graph. Among those to whom it does not apply are trees. However, trees are particularly easy to handle. In fact the co-criticality of trees is bounded by a constant depending only on the size of the tree and the number of colors. To establish this, let us introduce some necessary preliminaries.

\begin{definition}[BIBD] Given positive integers $n \geq k \geq \lambda \geq 1$, an $(n,k,\lambda)$-BIBD is a $k$-uniform hypergraph $H$ on vertex set $V$ of size $n$ such that for any distinct $v,w \in V(H)$, the number of $k$-edges containing both $v$ and $w$ is exactly $\lambda$. We say that a BIBD is resolvable (and denote it by RBIBD) if its edge set can be partitioned into perfect matchings.
\end{definition}
We will be using the following theorem of Ray-Chaudhuri and Wilson \cite{1973:Ray:existance}.
\begin{theorem}[Ray-Chaudhuri and Wilson \cite{1973:Ray:existance}]\label{thm: RBIBD}
    For any given $k$, there exists some $n_0$ such that for all $n\geq n_0$ satisfying $n= k \pmod{k(k-1)}$, there exists an $(n,k,1)$-RBIBD.
\end{theorem}
Next, as aligned with our usual trick of using extremal graphs as a base, we recall the Erd\H{o}s-Sós theorem regarding the Turán number of trees.
\begin{theorem}[Erd\H{o}s-Sós Theorem \cite{wood,scott,cummings}]\label{thm: ErdosSos}
  Let $T$ be a tree on $t+1$ vertices. Every graph with average degree strictly larger than $t-1$ contains $T$ as a subgraph.
\end{theorem}

Now we are ready to state our proposition on trees.
\begin{proposition}
    Let $s,t,r$ be positive integers satisfying $t\geq 2$ and $1\leq r \leq st$. Suppose $T_1,\dots,T_r$ are trees on $t+1$ vertices, then for sufficiently large $s$ we have $\Delta^*_{(T_1,\dots,T_r)}(st(t-1)+t) \leq r(t-1)$.
\end{proposition}
\begin{proof}
    Fix some sufficiently large $s$ and let $n \eqdef st(t-1)+t$ and therefore $n= t \mod{t(t-1)}$. By \cref{thm: RBIBD} there exists an $(n,t,1)$-RBIBD on the vertex set $[n]$ which we denote $\mathcal{H}$. Let $\mathcal{M}_1,\dots,\mathcal{M}_{st+1}$ be the decomposition of $\mathcal{H}$ into matchings. For $1\leq r \leq st$, let $G_r$ be the graph on $[n]$ where $u\sim v$ if and only if there exists some $t$-edge $e$ of $\mathcal{H}$ such that $e \in \underset{i\leq r}{\cup}\mathcal{M}_i$ containing both $u$ and $v$. We claim that $G_r$ is co-critical to $(T_1,\dots,T_r)$. First we note that $G_r \notarrows (T_1,\dots,T_r)$. Indeed, the following coloring scheme contains no monochromatic $T_i$ for any $i \in [r]$: Simply color an edge $uv$ by the unique index $\ell \in [r]$ such that there is a hyperedge $e \in \mathcal{M}_\ell$ containing both $u$ and $v$. Each color class is then the (vertex) disjoint union of $s(t-1)+1$ cliques of size $t$ each. Since each tree $T_i$ is of size $t+1$, this coloring scheme certifies that $G_r \notarrows (T_1,\dots,T_r)$. Next, we prove that $G_r + e' \arrows (T_1,\dots,T_r)$ for every non-edge $e'$. To see this note that $G_r$ is $r(t-1)$-regular, therefore $\bar{d}(G_r+e')>r(t-1)$ and hence by pigeon-hole any $r$-coloring of the edges of $G_r+e'$ has a color class, say $j \in [r]$, with average degree greater than $ t-1$. \cref{thm: ErdosSos} then guarantees a monochromatic $T_j$.
\end{proof}

For arbitrary sufficiently large $n$, take the largest $N=st(t-1)+t\leq n$ and add $n-N<t(t-1)$ isolated vertices to $G_r$ on $N$ vertices. By \cref{thm: ErdosSos}, a co-critical completion has at most $r(t-1)n/2$ edges, so at most $r(t-1)(n-N)/2=O_{r,t}(1)$ edges are added. For $t=1$ the edgeless graph suffices.

\section{Concluding Remarks}\label{sec: conclusion}

In this paper we have constructed Ramsey co-critical graphs with low maximum degree. We find the lower bound in Inequality~\eqref{eq: rholowerbound} intriguing in two ways: First, the lower bound only uses the loose restriction that the co-critical graphs must have diameter at most $\rho$, yet it turns out to be tight up to a constant factor on multiple occasions. Second, that the order of the target clique plays a role only through the constant factor and not in the exponent of $n$. Motivated by the first point, it is natural to wonder if the diameter condition determines, up to a constant factor, the co-criticality of $2$-edge-connected graphs. \\

Given $r$ graphs $H_1,\dots,H_r$, let us define the co-criticality exponent
\[
    \alpha(H_1,\dots,H_r) \eqdef \inf \left\{\alpha :
    \begin{array}{@{}l@{}}
        \text{there are infinitely many $(H_1,\dots,H_r)$-co-critical}\\
        \text{graphs $G$ with $\Delta(G)\leq v(G)^\alpha$}
    \end{array}
    \right\}.
\]
For a $2$-edge-connected graph $H$, we recall the definition 
\[\rho(H) \eqdef \underset{uv \in E(H)}{\max} \dist_{H-uv}(u,v).\]
If $G$ is $(H,\dots,H)$-co-critical then every two distinct vertices of $G$ must be at distance at most $\rho(H)$. Then we get 
\[\Delta(G)= \Omega_H\Bigl( n^{1/\rho(H)}\Bigr).\]
This paper confirms that this lower bound is tight when $H$ is a clique and an arbitrary number of colors and in the case $H=C_4$ with two colors. This begs the following question:
\begin{question}
    Is there a $2$-edge-connected graph $H$ where $\alpha(H,H)\neq 1/\rho(H)$?
\end{question}
In particular, one interesting starting point is to determine the co-criticality exponent of cycles.\begin{question}
    Is it true that for all $\ell \geq 5$, $\alpha(C_\ell,C_\ell)= \frac{1}{\ell -1}$?
\end{question}

We have seen earlier in the paper that there are graphs co-critical for trees with maximum degree bounded by a constant depending only on the size of the tree and the number of colors. It is worthwhile to characterize all such graphs. A good place to start is graphs with edge connectivity exactly $1$.\\

Lastly we are curious about extending Theorem \ref{thm: QuadTheorem} to multiple colors. The only missing piece is finding multiple pairwise disjoint Singer difference sets in $\Z_{q^2+q+1}$, which seems to be an interesting problem on its own.

\begin{question}
    For every integer $r \geq 3$, can we find $r$ pairwise disjoint Singer difference sets in $\Z_{q^2 + q + 1}$ for infinitely many prime powers $q$?
\end{question}

% Workshop Acknowledgement.
\noindent\textbf{Acknowledgment.} The research on this project was initiated during the 2026 research workshop of the Combinatorics and Graph Theory group at Freie Universität Berlin based on a problem suggested by Tibor Szabó. 
We thank all the organizers and the participants of this workshop. 
\\

\bibliographystyle{plain}
\bibliography{references}
\end{document}